\documentclass[11pt,a4paper]{article}
\usepackage[hmargin=18.5mm,vmargin=19mm,footskip=11mm]{geometry}
\usepackage{amsmath,amssymb,amsthm,mathtools}
\usepackage{iftex}
\ifPDFTeX\usepackage[T1]{fontenc}\usepackage{lmodern}\fi
\usepackage[bookmarksnumbered,hidelinks]{hyperref}
\hypersetup{pdftitle={Iterated logarithms in mixed off-diagonal Ramsey numbers},pdfauthor={Pan Wang and Qinghou Zeng}}
\AtBeginDocument{%
  \setlength{\abovedisplayskip}{4pt plus 2pt minus 2pt}%
  \setlength{\belowdisplayskip}{4pt plus 2pt minus 2pt}%
  \setlength{\abovedisplayshortskip}{3pt plus 2pt}%
  \setlength{\belowdisplayshortskip}{4pt plus 2pt minus 2pt}}
\newtheoremstyle{result}{5.5pt}{5.5pt}{\itshape}{}{\normalfont\bfseries}{.}{.5em}{}
\theoremstyle{result}
\newtheorem{theorem}{Theorem}[section]
\newtheorem{lemma}[theorem]{Lemma}
\newtheorem{proposition}[theorem]{Proposition}
\numberwithin{equation}{section}
\newcommand{\PG}{\mathrm{PG}}
\newcommand{\F}{\mathbb F}
\newcommand{\E}{\mathbb E}
\newcommand{\Prob}{\mathbb P}
\newcommand{\rr}{\mathbf r}
\newcommand{\ind}{\mathbf{1}}
\newcommand{\dist}{\operatorname{dist}}
\newcommand{\dn}[2]{\href{https://github.com/1337isnot1337/solved-conjectures/blob/d0708fd573d24624b7d98ac4cbcb42eb01298102/results/off-diagonal-ramsey-order/#1.md}{#2}}
\newcommand{\arx}[1]{\href{https://arxiv.org/abs/#1}{arXiv:#1}}
\title{Iterated logarithms in mixed off-diagonal Ramsey numbers}
\author{Pan Wang\footnote{Email: \href{mailto:panwang_hfut@163.com}{\nolinkurl{panwang_hfut@163.com}}}
}
\date{}
\begin{document}
\makeatletter
\begingroup
\renewcommand{\thefootnote}{\fnsymbol{footnote}}
\begin{center}
  {\fontsize{16pt}{19pt}\selectfont\bfseries\@title\par}
  \vspace{7pt}
  {\large\@author\par}
  \vspace{4pt}
  Center for Discrete Mathematics, Fuzhou University, Fujian, 350003, China
\end{center}
\endgroup
\setcounter{footnote}{0}
\makeatother
\allowdisplaybreaks[4]
\begin{abstract}
For fixed $r_1,\ldots,r_h\ge3$, we combine random blowups, ordered flag graphs and
a joint entropy argument to improve the general lower bound of He and Wigderson
for $R(r_1,\ldots,r_h,t)$ without their pseudorandomness assumption.
Our lower bound is sharp up to a constant factor in the following restricted model.
For each $i$ with $r_i\ge5$, the graph of colour $i$ must be a subgraph of an ordered flag graph in $\PG(r_i-1,q_i)$, where $q_i$ is prime or $q_i\le t^{7/4}$.
We maximise over all such fields and flag representations.
When all $r_i\in\{3,4\}$, we obtain the correct order for unrestricted colourings.
\end{abstract}

\noindent{\small\textit{2020 Mathematics Subject Classification.} Primary 05D10. Secondary 05C55, 05D40.}

\section{Introduction}
Determining the order of growth of Ramsey numbers is a fundamental problem in extremal
combinatorics. For positive integers $r$ and $t$, let $R(r,t)$ be the least positive integer
$n$ such that every graph on $n$ vertices contains a copy of $K_r$ or an independent set of
size $t$. We consider the off-diagonal case in which $r\ge3$ is fixed and $t\to\infty$.
All logarithms are natural. In 1980, Ajtai, Koml\'os and Szemer\'edi~\cite{AKS} proved that
\[
 R(r,t)\le C_r\frac{t^{r-1}}{(\log t)^{r-2}},
\]
where $C_r>0$ depends only on $r$. In 1995, Kim~\cite{Kim} proved a matching lower bound
for $r=3$, establishing $R(3,t)=\Theta(t^2/\log t)$.

Viewing the edges and non-edges of a graph as two colour classes leads to a natural
multicolour extension. Fix integers $h\ge1$ and $r_1,\ldots,r_h\ge3$, and put
$\rr=(r_1,\ldots,r_h)$ and $[h]=\{1,\ldots,h\}$. Let $R(\rr,t)=R(r_1,\ldots,r_h,t)$ be
the least positive integer $n$ such that every $(h+1)$-colouring of $E(K_n)$ contains
a $K_{r_i}$ in some colour $i\in[h]$ or a $K_t$ in the last colour.

In 1979, Erd\H{o}s and S\'os~\cite{ES} conjectured that $R(3,3,t)/R(3,t)\to\infty$
as $t\to\infty$. In 2005, Alon and R\"odl~\cite{AR} proved this conjecture
by combining estimates for the number of independent sets in pseudorandom graphs with
a random superposition argument. More generally, they showed that when
$r_1=\cdots=r_h=3$, $R(\rr,t)$ grows as $t^{h+1}$ up to polylogarithmic factors.
The following theorem, proved in 2020, extends this result to arbitrary fixed clique sizes.

\begin{theorem}[He and Wigderson~\cite{HW}]\label{thm:HW}
Let $S=\sum_{i=1}^h(r_i-2)$. Suppose that for each $i\in[h]$ there is a family of
$K_{r_i}$-free pseudorandom graphs that is weakly optimal with parameter $\alpha_i>0$
and contains a graph of every order. Then, for all sufficiently large $t$,
\[
 c\,\frac{t^{S+1}}{(\log t)^{2S}}\le R(\rr,t)\le C\,\frac{t^{S+1}}{(\log t)^S},
\]
where $c,C>0$ depend only on $S$ and $\alpha_1,\ldots,\alpha_h$.
\end{theorem}

Combining Brada\v{c}'s counting estimate~\cite{Br} with the random blowup argument
in~\cite{HW} removes the pseudorandomness assumption, which is used
only for the lower bound.

Recent progress has narrowed the logarithmic gap between these
bounds and closed it in several important cases.
For $r=4$, Mattheus and Verstra\"ete~\cite{MV} proved that
$R(4,t)=\Omega(t^3/(\log t)^4)$.
Chen~\cite{Ch} and Shangguan~\cite{Sh} independently matched
the classical upper bound~\cite{AKS}, establishing
$R(4,t)=\Theta(t^3/(\log t)^2)$.
For each fixed $r\ge5$, the sharp logarithmic exponent $r-2$
was determined in~\cite{O5,O6}, and the refined lower bound
$R(r,t)\ge c_r t^{r-1}/((\log t)^{r-2}(\log\log t)^{r-2})$
was obtained in~\cite{D} for some $c_r>0$.
In the multicolour setting, Andrades, Campos and Morris~\cite{ACM}
proved that for every fixed $h\ge2$ and $r_{1}=\dots=r_{h}=3$,
$R(r_{1},\dots,r_{h},t)
=\Theta(t^{h+1}/(\log t)^h)$.
In particular, $R(4,t)=\Theta(R(3,3,t))$.
Since both cases have $S=2$, this suggests that the order of
$R(\mathbf r,t)$ may depend on $\mathbf r$ only through $S$.
Motivated by these results,
we improve the general lower bound of He and Wigderson~\cite{HW}
and determine the order of $R(\mathbf r,t)$ for any mixture
of threes and fours.


\begin{theorem}\label{thm:main}
Fix integers $r_1,\ldots,r_h\ge3$ and let
$S=\sum_{i=1}^h(r_i-2)$ and $B_5=\sum_{i:r_i\ge5}(r_i-2)$.
There exist constants $c,C>0$ depending only on $\rr$ such that for all sufficiently large $t$,
\begin{equation}\label{eq:main}
 c\,\frac{t^{S+1}}{(\log t)^S(\log\log t)^{B_5}}
 \le R(\rr,t)
 \le C\,\frac{t^{S+1}}{(\log t)^S}.
\end{equation}
In particular, if $r_i\in\{3,4\}$ for every $i\in[h]$, then
$R(\rr,t)=\Theta(t^{S+1}/(\log t)^S)$.
\end{theorem}

The construction yielding the lower bound in~\eqref{eq:main} uses ordered flag graphs
for the colours in $F_5=\{i\in[h]:r_i\ge5\}$. Our second result shows that, when $B_5>0$,
the factor $(\log\log t)^{B_5}$ is unavoidable in the ordered flag model defined below.

A flag in the projective space $\PG(d,q)$ is a pair $(x,H)$ consisting of a point $x$
and a hyperplane $H$ through $x$. Following Brada\v{c}~\cite{Br}, we form the ordered flag
graph of a sequence $(x_v,H_v)_{v=1}^n$ by joining $u<v$ exactly when $x_u\in H_v$
and $x_v\notin H_u$. If $v_1<\cdots<v_k$ form a clique, then for $2\le j\le k$ the
hyperplane $H_{v_{j-1}}$ contains $x_{v_1},\ldots,x_{v_{j-1}}$ but misses $x_{v_j}$.
The points therefore have linearly independent representatives in the $d$-dimensional
vector space corresponding to $H_{v_k}$. Hence $k\le d$ and the graph is $K_{d+1}$-free.

Write $\omega(G)$ and $\alpha(G)$ for the clique and independence numbers of $G$.
For $F\subseteq[h]$, let $M_F(\rr,t)$ be the largest $n$ admitting graphs
$G_1,\ldots,G_h$ on $[n]$ with $\omega(G_i)<r_i$ for all $i$ and
$\alpha(G_1\cup\cdots\cup G_h)<t$. For $i\in F$ we further require $G_i$ to be a subgraph
of an ordered flag graph in $\PG(r_i-1,q_i)$. We allow any prime $q_i$. If $q_i=p^e$ with $p$ prime and $e\ge2$,
we require $q_i\le t^{7/4}$. Fields and vertex orders may differ, and flags may repeat.
We call such a family admissible.

Colour each edge of the union by any $i$ for which it belongs to $G_i$, and all remaining
edges by $h+1$. This colouring avoids the prescribed cliques. Conversely, the first $h$
colour classes of any such colouring form an admissible family for $F=\varnothing$.
Thus $M_F(\rr,t)\le M_\varnothing(\rr,t)=R(\rr,t)-1$.~We complete the proof of the following theorem in Section~\ref{sec:upper}.

\begin{theorem}\label{thm:flags}
Let $F_5\subseteq F\subseteq[h]$ and put $B=\sum_{i\in F}(r_i-2)$. Then
\begin{equation}\label{eq:restricted}
 M_F(\rr,t)=\Theta\left(
 \frac{t^{S+1}}{(\log t)^S(\log\log t)^B}\right).
\end{equation}
The lower bound holds even if all colours in $F$ use the same prime field and vertex order.
\end{theorem}

The prime-field case of~\eqref{eq:restricted} was proved in~\cite{D}
for $h=1$, $r_1\ge4$ and $F=\{1\}$.
When $B_5>0$, it remains open whether the factor $(\log\log t)^{B_5}$ in~\eqref{eq:main}
is necessary for unrestricted colourings.

Both lower bounds use a random array with one row per vertex and one column per colour.
We first show that with high probability there is no large common independent set. We then
restrict the flag columns to suitable subspaces to exclude the prescribed cliques. Choosing rows after seeing the array can make the columns dependent. Adapting the entropy method of~\cite{D,O6}, we bound the joint entropy of the
selected flags from below by counting the choice of rows only once and from above by compressing
each flag column. For the upper bound in~\eqref{eq:restricted}, we reduce each flag colour in turn to the plane
and eliminate the other colours to bound its field order.

\pdfbookmark[2]{Organisation of the paper}{outline}%
Section~\ref{sec:hosts} constructs the array and begins the proof of
Proposition~\ref{prop:tail}. Section~\ref{sec:local} completes the proof using two covering lemmas
derived in Section~\ref{sec:geored} from the estimates in Appendices~\ref{ap:geometry} and~\ref{ap:ordered}.
We prove Theorem~\ref{thm:main} and the lower bound in~\eqref{eq:restricted}
in Section~\ref{sec:lower}, and the matching upper bound in Section~\ref{sec:upper}.

\section{Common independent sets in the random construction}\label{sec:hosts}
\noindent\pdfbookmark[2]{Sampling with replacement}{sampling-replacement}%
Fix $F_5\subseteq F\subseteq[h]$. Since $S-B=\sum_{i\notin F}(r_i-2)$, the target order in~\eqref{eq:restricted} factors as
\[
 \frac{t^{S+1}}{(\log t)^S(\log\log t)^B}
 =t\left(\frac{t}{\log t}\right)^{S-B}
   \left(\frac{t}{\log t\,\log\log t}\right)^B .
\]
For $i\notin F$, where $r_i\in\{3,4\}$, a random blowup~\cite{AR,HW} contributes a factor
$Q^{r_i-2}$ with $Q=\Theta(t/\log t)$. For $i\in F$, an ordered flag graph contributes a
factor $q^{r_i-2}$ with $q=\Theta(t/(\log t\,\log\log t))$.

A random blowup assigns independent uniform host vertices to the rows and joins two rows
if and only if their labels are adjacent. Write $e(G)$ for the number of edges of $G$.

\begin{lemma}\leavevmode\label{lem:sampling}
Let $r\in\{3,4\}$ and let $Q=2^{2m+1}$ for a sufficiently large integer $m$. For some absolute
constant $C_0>0$, there is a $K_r$-free graph $H_r$ such that, for each $u\ge C_0Q\log Q$,
independent uniform samples $X_1,\ldots,X_u$ from $V(H_r)$ satisfy
\[
 \Prob\bigl(e(H_r[\{X_1,\ldots,X_u\}])=0\bigr)
 \le \left(\frac{C_0}{Q^{r-2}}\right)^u.
\]
\end{lemma}
\begin{proof}
Let $H_4$ be Shangguan's $K_4$-free graph~\cite{Sh} and $H_3$ the triangle-free graph induced by a neighbourhood.
The order and degree of $H_4$ are $1+Q+\cdots+Q^5$ and $Q^3(Q+1)/2$, so $Q^{r+1}/2\le n=|V(H_r)|\le2Q^{r+1}$.
Let $A_j$ count ordered independent $j$-tuples of distinct vertices in $H_r$. Put $\ell=\lceil LQ\log Q\rceil$,
where $L>0$ is the absolute constant in Shangguan's counting bound. Since $H_3$ is induced in $H_4$, we have
$A_\ell\le\ell!(CQ^3/\ell)^\ell\le(CQ^3)^\ell$ for both graphs, with $C\ge1$ absolute.

Fix the positions where the $j$ distinct labels first appear. At most $A_j j^{u-j}$ samples have independent support.
If $j\ge\ell$ and $A_j>0$, all $j!$ permutations of one independent set contribute to $A_j$.
Shearer's inequality~\cite{CGFS} on the $\ell$-coordinate projections gives
$(j/e)^j\le j!\le A_j\le A_\ell^{j/\ell}\le(CQ^3)^j$.
Thus $j\le eCQ^3$ and $A_j j^{u-j}\le(eCQ^3)^u$.
Take $C_0=\max\{3L,4eC\}$. If $j<\ell$, then $j\le Q^2$ and $3j\le u$, so
$n^j j^{u-j}\le 2^u Q^{2u+3j}\le(2Q^3)^u$. Sum over at most $2^u$ choices and divide by $n^u$.
\end{proof}

\leavevmode\pdfbookmark[2]{Proposition \ref{prop:tail}. Common independent sets}{common-set}%
For a large prime $q$, put $R_q=q\log q\log\log q$. Choose $Q=2^{2m+1}$ with $m$ maximal
subject to $C_0Q\log Q\le R_q$, so $Q=\Theta(q\log\log q)$. By Lemma~\ref{lem:sampling},
for any fixed set of $u\ge R_q$ rows, the probability that it is independent in every blowup
is at most $(C_1Q^{B-S})^u$, where $C_1=C_0^{h-|F|}$.

Put $a=|F|$ and $d=\max(\{3\}\cup\{r_i-1:i\in F\})$. Take an $N\times h$ array of independent entries with
$N=\lfloor R_q q^{a(d-1)}Q^{S-B}\rfloor$. Column $i$ defines a graph $G_i$ on $[N]$ using uniform flags in $\PG(d,q)$ in row order for $i\in F$ and a random blowup of $H_{r_i}$ otherwise. Each clique in the blowup maps injectively into $H_{r_i}$.
A subsequence is \emph{consistent} in column $i$ if it is independent in $G_i$, and \emph{consistent} if it is independent in $G_1\cup\cdots\cup G_h$.

The following proposition is the key ingredient in the proofs of both lower bounds.
\begin{proposition}\label{prop:tail}
For some $C>0$ depending only on $\rr$ and all sufficiently large primes $q$,
\[
 \Prob\bigl(\alpha(G_1\cup\cdots\cup G_h)\ge C R_q\bigr)\le e^{-R_q}.
\]
\end{proposition}

In Section~\ref{sec:lower} we apply Proposition~\ref{prop:tail} with $CR_q\le t$ and $R_q=\Theta(t)$.
Restricting each flag column $i\in F$ to a random subspace of projective dimension $r_i-1$
changes its contribution in expectation from $q^{d-1}$ to $\Theta(q^{r_i-2})$.
This yields the lower bound in~\eqref{eq:restricted} and, on taking $F=F_5$, that in~\eqref{eq:main}.

A union bound suffices for $F=\varnothing$. Otherwise, if long consistent subsequences occurred too often,
the same bound would force their flags to have more joint entropy than compression allows.

Let $E_z$ be the event that some $u$ rows independent in all blowups have a prescribed $u\times a$
flag array $z$ in order. Each flag has probability at most $q^{1-2d}$, so for $u\ge R_q$ independence gives
\begin{equation}\label{eq:common-rows}
 \Prob(E_z)\le\binom Nu q^{-a(2d-1)u}(C_1Q^{B-S})^u
 \le\left(\frac{eC_1R_q}{u q^{ad}}\right)^u .
\end{equation}
We count the choice of rows only once. If $F=\varnothing$, the $u\times0$ array $z$ is unique. Taking $u=\lceil CR_q\rceil$ with $C\ge e^2 C_1$ gives $\Prob(E_z)\le(eC_1/C)^u\le e^{-R_q}$, proving Proposition~\ref{prop:tail} in this case.

Suppose $a\ge1$. In~\eqref{eq:common-rows} the powers of $Q$ cancel, leaving $q^{-d}$ per flag. Taking negative logarithms
gives an extra $\log(u/R_q)-O(1)$ per row beyond $ad\log q$. For $u=\lceil CR_q\rceil$ this grows with $C$.
If Proposition~\ref{prop:tail} fails, it fails for a fixed $F$ since there are finitely many choices. Thus for each integer $\lambda\ge2$ we can choose an exceptional prime $q$ for
$C=\lambda^{12}$ with $\lambda\le\log\log\log q$. Let $\lambda\to\infty$ and put
\begin{equation}\label{eq:parameters}
 \kappa=\lambda^{12}\log\log q,\qquad k=\lfloor\lambda^{12}R_q\rfloor=\lfloor q\kappa\log q\rfloor .
\end{equation}
As in~\cite{D}, condition on the event $\mathcal A$ that a consistent $k$-set exists and choose one by a fixed
rule. We have $\Prob(\mathcal A)\ge e^{-R_q}$. Entropies are in nats under this conditional law.
Since~\eqref{eq:common-rows} counts the choice of rows only once, the following entropy bound
applies even when the deletions in Section~\ref{sec:local} depend on all the columns.

\begin{lemma}\label{lem:entropy}
Choose any subsequence of these rows, possibly at random. Let $Z$ be its $n\times a$ flag array in row order, recording $n$ but omitting row indices. If $n\in\{0\}\cup[k/2,k]$, then
\[
 H(Z)\ge (ad\log q+12\log\lambda-O(1))\,\E n .
\]
\end{lemma}
\begin{proof}
If $z$ is a value of $Z$ with length $u>0$, then $u\ge k/2\ge R_q$ and $R_q/u=O(\lambda^{-12})$.
For any selection rule, $Z=z$ implies $E_z$. Hence~\eqref{eq:common-rows} gives
$\Prob(Z=z\mid\mathcal A)\le e^{R_q}\Prob(E_z)\le\exp\{-u(ad\log q+12\log\lambda-O(1))\}$.
The last bound also holds for $u=0$. Take expected negative logarithms.
\end{proof}

It suffices to find one such subsequence with $\E n\ge k/2$ and $H(Z)\le a(d\log q+O(1))\E n$.
Marking a few flags leaves $O(q^d)$ choices per remaining flag. We must control the cost of the marks.

Write a flag as $(x,y)$ with $x$ a point and $y$ a dual point, and write $x\perp y$ if $y(x)=0$.
Reversing the order and exchanging sides preserves consistency. For a vector subspace $W$ write
$W^\perp$ and $\PG(W)$ for its annihilator and set of one-dimensional subspaces.
Let $e(U,V)$ count incidences in $U\times V$. In $\PG(j,q)$ put $\pi_j=(q^j-1)/(q^{j+1}-1)$.
For any probability measure $\mu$ on the points of $\PG(d,q)$,
\begin{equation}\label{eq:variance}
\begin{aligned}
 \bigl|e(U,V)-\pi_d|U|\,|V|\bigr|&\le q^{(d-1)/2}\sqrt{|U||V|},\\
 \sum_y\big(\Prob_{x\sim\mu}(x\perp y)-\pi_d\big)^2
   &\le q^{d-1}\sum_x\mu(x)^2 .
\end{aligned}
\end{equation}
Let $M$ be the point--hyperplane incidence matrix, $I$ the identity matrix and $J$ the all-ones matrix.
Counting hyperplanes through two distinct points gives
\[
 MM^{\mathsf T}=q^{d-1}I+\frac{q^{d-1}-1}{q-1}J.
\]
The second term vanishes on centred vectors.
Both estimates hold in every projective dimension $j\ge2$ and with the roles of points and hyperplanes interchanged.

Adapting the scans in~\cite{O6}, which build on Brada\v{c}'s method~\cite{Br}, we process
the slots of each flag column in order.
For each dual point $z$ let $V(z)$ be the vector span of the second endpoints of earlier marked flags
whose first endpoints lie in $\ker z$. Put $\mathcal R_j=\{z:\dim V(z)\le j\}$. For the current flag $(x,y)$,
consistency gives $x\perp b$ for each earlier marked flag $(w,b)$ with $w\perp y$.
Thus $x\perp V(y)$ and $r=\dim V(y)\le d$.

Call the slot popular if $y\subseteq V(z)$ for at least $|\mathcal R_r|/(16q)$ points
$z\in\mathcal R_r$. Each such $V(z)$ contains at most $2q^{r-1}$ points, giving $O(q^r)$ choices for $y$, each
with at most $2q^{d-r}$ partners $x$ since $\dim V(y)=r$.
Otherwise, if $x$ is incident with at most $|\mathcal R_r|/(8q)$ points of $\mathcal R_r$,
the variance bound in~\eqref{eq:variance} applied by duality to the uniform law on $\mathcal R_r$
gives $O(q^{d+1}/|\mathcal R_r|)$ choices for $x$. Each has at most $|\mathcal R_r|/(8q)$ partners
$y\in\mathcal R_r$, again giving $O(q^d)$ flags.

In all other cases mark $(x,y)$. At least $|\mathcal R_r|/(16q)$ points $z\in\mathcal R_r$
satisfy $x\perp z$ and $y\not\subseteq V(z)$, so their ranks increase.
At least $|\mathcal R_r|/(16q(r+1))$ of these points have the same old rank $j\le r$.
All points in this group leave $\mathcal R_j$. Since $\mathcal R_j\subseteq\mathcal R_r$, it loses at least a
$1/(16q(d+1))$ fraction of its points. The $d+1$ sets only shrink and start with $O(q^d)$ points,
giving $O_d(q\log q)$ marks.

Repeat in reverse with sides exchanged and fresh marks. At each slot unmarked in both scans, intersect the two candidate sets in the original coordinates. Each scan imposes its ranks, rules, marks and the condition $x\perp V(y)$ in its own coordinates.
This \emph{scan domain} contains the entry and has size at most $e^{h_0}$, where $d\log q\le h_0=d\log q+O_d(1)$.

Recording the marked flags in full could cost $O_d(q(\log q)^2)$ nats per column. To reduce this
cost, suppose a message of entropy at most $kD$, $D\ge1$, specifies $n$ and a set of at most
$q^de^{\kappa D}$ possible flags per slot. The extra $\kappa D$ nats per mark then cost $O_d(kD)$ per column
since $q\kappa\log q<k+1$. Let $\theta_0$ record the message, the rank and rule masks and all marked
flags. Write $\mathcal U_i$ for the slots in column $i\in F$ unmarked in both scans.
Write $H_\theta,I_\theta$ for entropy and mutual information under the conditional law at the realised history $\theta$.
For a set $V$ of unmarked slots write $Z_V$ for its entries and call
$|V|h_0-H_\theta(Z_V)$ their entropy deficit.
\begin{lemma}\label{lem:deficit}
Suppose $Z$ is as in Lemma~\ref{lem:entropy} and the message satisfies the bounds above. Then
\begin{equation}\label{eq:joint}
 \sum_{i\in F}\E\big[|\mathcal U_i|h_0-H_{\theta_0}(Z_{\mathcal U_i})\big]+(\E n)\log\lambda
 \le C_{a,d}\,kD .
\end{equation}
\end{lemma}
\begin{proof}
Count each marked slot once, even if both scans mark it. With $m=an-\sum_{i\in F}|\mathcal U_i|$,
the message, masks and marked flags cost
$H(\theta_0)\le kD+O_{a,d}(k)+(h_0+\kappa D)\E m$.
Since $m=O_{a,d}(q\log q)$, conditional subadditivity gives
\[
 H(Z)+\sum_{i\in F}\E\big[|\mathcal U_i|h_0-H_{\theta_0}(Z_{\mathcal U_i})\big]
 \le ah_0\E n+O_{a,d}(kD).
\]
Subtract the bound in Lemma~\ref{lem:entropy}. Since $h_0=d\log q+O_d(1)$ and
$12\log\lambda-O(1)\ge\log\lambda$ for large $q$, we can fix $C_{a,d}$ in terms of $a,d$ alone.
\end{proof}

\section{Flag compression and the proof of Proposition~\ref{prop:tail}}\label{sec:local}
By Lemma~\ref{lem:deficit}, dropping the nonnegative deficits in~\eqref{eq:joint} gives
$(\E n)\log\lambda\le C_{a,d}\,kD$.
Since $\lambda\to\infty$, it suffices to reduce $D$ to a constant while retaining at least $k/2$ rows on average.

\subsection{Two-pass exposure and usable blocks}

Initially $n=k$ and $D=d\log q/\kappa$ allows all flags at each slot, so no message is needed.
We cannot simply discard the marked flags, since they determine the domains of the unmarked slots.
Instead we describe slightly larger domains and discard a few more slots. Put
\begin{equation}\label{eq:scale}
 \sigma=\log q,\qquad 1\le D\le d\sigma/\kappa,\qquad K=D\log\sigma,\qquad P=K\lambda .
\end{equation}
Since $P=\kappa D/\lambda^{11}$, a set of $q^de^{O(P)}$ flags has size at most $q^de^{\kappa D/\lambda}$ for large $q$.
We use~\eqref{eq:joint} to cover most of a column by one such set and bound the number of possible sets.

\begin{proposition}\label{prop:local}
\leavevmode\pdfbookmark[3]{Proposition \ref{prop:local}. A common set for one column}{compression0}%
Let $X=(X_1,\ldots,X_n)$ be a random consistent flag column with $n\le k$. Suppose $\theta_0$
specifies $n$, the set $U_0$ of slots unmarked in both scans and, for each such slot, its scan
domain and the rank and rule in each scan. If $\E[|U_0|h_0-H_{\theta_0}(X_{U_0})]\le L_0 kD$ for fixed $L_0>0$,
there is a random flag set $\mathcal D=\mathcal D(X)$ that
takes at most $\exp\{O(kD/\lambda^{10})\}$ values and satisfies
\[
 |\mathcal D|\le q^de^{O(P)},\qquad
 \E|\{j\in[n]:X_j\notin\mathcal D\}|=O(k/\log\sigma).
\]
The bounds are uniform in $D$ and the law of $(X,\theta_0)$, with constants depending only on $d,L_0$.
\end{proposition}

Keeping rows covered in all flag columns, we record the sets and the new length.
This reduces $D$ to $\max\{1,D/\lambda\}$ at an expected cost of $O(k/\log\sigma)$ rows.
We group slots by projection size so that representatives can test targets in other blocks of the same class.

For $i\in U_0$ let $r,r'$ be its forward and reverse ranks. As in~\cite{O6}, write $A_i,B_i$
for bounds on the two projection sizes of its scan domain. Call $i$ \emph{high-rank} if it
is popular in both scans and $r+r'>d+1$, and \emph{reciprocal} otherwise. In the latter case
the projection sizes have product $O(q^{d+1})$ by the low incidence bound or $r+r'\le d+1$.
For such $i$, truncate the logarithm of the second projection size to $[\sigma,d\sigma]$
and denote the result by $u_i$. Since each projection has size at most $2q^d$, for $C_d$ sufficiently large we may take
\[
 (A_i,B_i)=
 \begin{cases}
 (C_dq^{r'},C_dq^r) & \text{if $i$ is high-rank},\\
 (C_dq^{d+1}e^{-u_i},C_de^{u_i}) & \text{if $i$ is reciprocal}.
 \end{cases}
\]
At high rank each first endpoint has at most $2q^{d-r'}$ partners and each second endpoint at most $2q^{d-r}$.

Given $\theta_0$, group high-rank slots by $(r,r')$ and reciprocal slots by the integer bands
$|u_i-r_0\sigma|\le10K$ for $1\le r_0\le d$ and the intervening open bands.
In open bands we use sparse incidences. Elsewhere we must also detect frequent hits.
Split each class in order into blocks of $4T$ slots, where $T=\lceil qP\rceil$.
By~\eqref{eq:parameters} and~\eqref{eq:scale},
$\log\sigma\le K\le d\sigma/\lambda^{12}$, $P=o(\sigma)$, $k/(4T)\le\sigma^2$,
$T\sigma/K=O(k/\log\sigma)$ and $qP\sigma=O(kD/\lambda^{11})$.
Marks and incomplete blocks account for $O_d(q\sigma+T)=O(k/\log\sigma)$ slots.

We adapt the \dn{foundations}{two-pass exposure} of~\cite{D}. In each block we use the first half for
representatives and the second for targets, then swap halves. Each pass starts
afresh from $\theta_0$ in each class. Given $\theta_0$, order the representative halves uniformly, independently across
blocks and of $X$. Reveal the next flag per block in each of $T$ rounds, with at least $T+1$ choices.
For a fixed class, pass and round let $E$ index the representatives and $\mathcal U$ the unexposed slots in these
blocks, including $E$. Before revealing $X_E$, let $\theta$ record $\theta_0$, past choices and
values, and $E$. For $i\in\mathcal U$ let $\mathcal B_i$ be its block and $\mu_i$ the law of $X_i$
given $\theta$. The weight of slot $i$ reflects its entropy deficit and the information from other blocks. Put
\[
 \delta_i=h_0-H_\theta(X_i),\qquad I_i=I_\theta(X_i;X_{E\setminus\mathcal B_i}),
 \qquad w_i=1+\delta_i+T I_i .
\]

Let $\bar\mu_i$ be $\mu_i$ with atoms heavier than $q^{-d}e^K$ removed, without renormalising.
Call $x$ good if its marginal satisfies $e^{-K}\le A_i\bar\mu_i(x)\le e^{6K}$, and similarly for $y$ with $B_i$.
In open bands we impose an additional test on good $x$, requiring
$\bar\mu_j(y\text{ good},\,x\perp y)\le1/(q\lambda)$ for each representative $j$ in a later block.
Test good $y$ dually against earlier blocks. Retain flags of $\bar\mu_i$ with both endpoints good
and passing all applicable tests.
A block is usable if its representative retains mass at least $0.9$. Otherwise we lose its
$2T$ targets in this pass, hence the extra weight below. Constants may depend on $d,L_0$.

\begin{lemma}\label{lem:usable}
\leavevmode\pdfbookmark[3]{Lemma \ref{lem:usable}. Exposure and usable blocks}{compression3}%
Some round depending only on the law satisfies
\begin{equation}\label{eq:round}
 \E\left[\sum_{i\in\mathcal U}w_i +4T\sum_{i\in E} w_i\right]=O_{d,L_0}(kD).
\end{equation}
In this round the expected number of targets in unusable blocks or failing retention
is $O(k/\log\sigma)$.
\end{lemma}
\begin{proof}
Let $\mathcal O$ denote the independent orders. After $s$ rounds let $\Phi_s$ be the sum of the individual
deficits in the full blocks of this class, freezing each just before its slot is revealed.
For $0\le s\le T$, averaging over the revealed values gives
$\E[\Phi_s\mid\theta_0,\mathcal O]\le |U_0|h_0-H_{\theta_0}(X_{U_0})$.
This follows by the chain rule and subadditivity within batches, taking all unrevealed slots of $U_0$
as the last batch and omitting only nonnegative deficits.
In round $s+1$ with $s<T$, conditioning on the current history $\theta$ gives
\[
 \E[\Phi_{s+1}-\Phi_s\mid\theta]
 =\sum_{i\in\mathcal U\setminus E} I_\theta(X_i;X_E)
 \ge\sum_{i\in\mathcal U\setminus E}I_i .
\]
Averaging gives $\E\sum_{i\in\mathcal U}\delta_i\le L_0kD$ in each round and, by telescoping,
$\sum_{\rm rounds}\E\sum_{i\in\mathcal U\setminus E}I_i\le L_0kD$.

For each $i\in\mathcal U$, condition on $\theta_0$, the past and the current choices in all
other blocks. The choice in $\mathcal B_i$ is then independent of $X$. Since $I_i$ omits
the entire block $\mathcal B_i$, this choice affects neither $\delta_i$ nor $I_i$.
Thus $w_i$ is fixed and $i$ is chosen with probability at most $1/(T+1)$. It follows that
$\E\sum_{i\in E}w_i\le T^{-1}\E\sum_{i\in\mathcal U\setminus E}w_i$.
By the preceding bounds, $\E\sum_{i\in\mathcal U\setminus E}w_i$ averages $O_{d,L_0}(kD)$ over the $T$ rounds.
Since $1+(4T+1)/T\le6$, this gives~\eqref{eq:round}.

Stop before revealing this round. If the heavy flags have total mass $p$, there are at most
$q^de^{-K}$ of them. Recording first whether $X_i$ is heavy gives
$H_\theta(X_i)\le\log 2+p(d\sigma-K)+(1-p)h_0$, so $pK\le\delta_i+\log 2$.
Each lower cutoff costs at most $e^{-K}$ in mass. At most $A_i e^{-6K}$ first points exceed the upper cutoff.
They account for $O(q^d e^{-3K})$ flags in the scan domain by \eqref{eq:variance}
in reciprocal bands and by the partner bound at high rank. Their remaining mass
is $O(e^{-2K})$, and the other side is identical.

A hit is an incidence. For flags $(x,b),(c,y)$ in this order, a conflict means
$x\perp y$ and $c\not\perp b$. Under the product of $\mu_i$ and the joint law of
$X_{E\setminus\mathcal B_i}$, let $v$ be the probability of any conflict involving $i$.
Consistency excludes conflicts under the original law, so relative entropy gives
$I_i\ge-\log(1-v)\ge v$.

For $i<j$ in the open band between $r_0\sigma$ and $(r_0+1)\sigma$, fix good endpoints $x,y$ and
condition $\bar\mu_i,\bar\mu_j$ on these endpoints independently. By the band
margins the atom bounds for $b,c$ are $O(q^{1-r_0}e^{-8K})$ and $O(q^{r_0+1-d}e^{-8K})$.
Thus $r_0+1$ independent draws $b_1,\ldots,b_{r_0+1}$ are linearly independent with probability
$1-o(1)$, since the projectivisation of an $r_0$-dimensional space has at most $2q^{r_0-1}$ points. Their common annihilator
then has at most $2q^{d-r_0-1}$ points, of conditional $c$-mass $o(1)$. Hence
$1-o(1)\le\Prob(\exists\,\ell\le r_0+1:\ c\not\perp b_\ell\mid x,y)
\le(r_0+1)\Prob(c\not\perp b\mid x,y)$.
As $r_0+1\le d$, this gives $\Prob(c\not\perp b\mid x,y)\ge1/(2d)$.

For each good $x$ failing the first test, choose a witnessing representative $j$ using only
$x,\theta$. Under the product law, nonheavy flags at $j$ with good $y$ satisfying $x\perp y$ have mass $>1/(q\lambda)$.
The conflict events for distinct $x$ are disjoint, so the rejected $\bar\mu_i$-mass is at most
$2dq\lambda v\le2dq\lambda I_i$. The other test is dual.
The total rejected mass at $i$ is $O((1+\delta_i)/K+q\lambda I_i)=O(w_i/K)$.
For an unusable representative this mass exceeds $0.1$, so $2T=O(Tw_i/K)$ accounts for all its targets.
Summing and applying~\eqref{eq:round} gives an expected loss of $O(kD/K)=O(k/\log\sigma)$.
\end{proof}

\subsection{Covering the retained flags}\label{sec:covering}

For each class and pass, we now construct a set of flags covering all but $O(k/\log\sigma)$
of the retained targets in expectation.
In the round of Lemma~\ref{lem:usable}, let $\mathcal T$ index retained targets in usable blocks.
Before revealing $X_E$, normalise each usable representative's retained measure to $\nu_i\le\bar\mu_i/0.9$.
Using only $\theta$ and without conditioning on $\mathcal T$, we choose representatives, called donors,
to test targets in other blocks.

We turn marginals into sets by a \hypertarget{sampling}{sampling observation}. If $\max_z\mu(z)\le1/m_{\rm s}$ for a law $\mu$ and $m_{\rm s}\ge qe^{2K}$, select each $z$ independently with probability $m_{\rm s}\mu(z)$. With probability $1-o(1)$ the size is within ten per cent of its mean $m_{\rm s}$ and every opposite point of hit probability at most $2/(q\lambda)$ meets at most a $4/(q\lambda)$ fraction of the sample. This follows by Chernoff and a union bound since $\sigma=o(m_{\rm s}/(q\lambda))$.

To bound the number of possible covering sets, we encode them as follows. Let $q$ be prime.
The domains $U,V$ are known in advance or determined by earlier records.
Only the encoder is given the supports. Before seeing the input, assign an independent
public table to each decoded history and call number. Each table contains $2^w$ independent
proposals based only on decoded data. If each succeeds with probability at least $e^{-R}$,
send the first successful index in $w=\lceil(R+\log q)/\log 2\rceil$ bits.
The failure probability is at most $\exp(-2^we^{-R})\le e^{-q}$.
The index costs at most $w\log 2$ nats. We charge all decoding parameters, including
$O(\sigma)$ bits per length and one bit to signal failure.

For each fixed input and target in the next two lemmas, probabilities are taken over fresh tables.
The encoder chooses the record without knowing the target. On failure we return
$\varnothing$ and count the target as missed. As $\lambda\to\infty$ along~\eqref{eq:parameters},
the bounds are uniform in $D$ in~\eqref{eq:scale}, the number of pairs and the input sets.
When applying the lemmas, we average the loss over the inputs, auxiliary choices and tables.
We then fix the tables jointly without increasing the mean loss. We use the pointwise
estimates only before fixing the tables.

Fix $C_*\ge1$. For a nonempty set $A$ on either side of $\PG(d,q)$, put
\[
 \mathcal L(A)=\{z:|z^\perp\cap A|\le C_*|A|/(q\lambda)\},
\]
where $z$ ranges over the opposite side. The decoding rule is fixed in advance.
The constants $c,C>0$ depend only on $d$ and $C_*$. Each $O(K)$ in the hypotheses
denotes an error of absolute value at most $C_*K$.

\begin{samepage}
To construct a small set of flags that covers almost all the retained targets and admits a short
description, we need the following two covering lemmas. The first treats a single sparse pair
of point and hyperplane sets, and the second an ordered family of such pairs.

\begin{lemma}
\leavevmode\label{in:A}\pdfbookmark[3]{Lemma \ref{in:A}. One sparse pair}{compression1}%
Let $S_1\subseteq U$ and $T_1\subseteq V$ lie on opposite sides of $\PG(d,q)$ with
\[
 |S_1||T_1|\ge q^{d+1}e^{-C_*K},\qquad e(S_1,T_1)\le \frac{C_*|S_1||T_1|}{q\lambda}.
\]
Using at most $CqP\bigl(P+\log\frac{|U||V|}{|S_1||T_1|}\bigr)$ bits in total, we can specify random sets
$U'\subseteq U$ and $V'\subseteq V$. They satisfy $|U'|\le Cq^{d+1}/|T_1|$, $|V'|\le Cq^{d+1}/|S_1|$ and
\[
 \Prob\bigl(|U'\cap S_1|\ge0.99|S_1|,\ |V'\cap T_1|\ge0.99|T_1|\bigr)\ge1-Ce^{-cq}.
\]
Moreover, for each fixed $u\in U\cap\mathcal L(T_1)$ and each fixed $v\in V\cap\mathcal L(S_1)$,
\[
 \Prob(u\notin U')\le\sigma^{-100},\qquad \Prob(v\notin V')\le\sigma^{-100}.
\]
\end{lemma}
\end{samepage}

\begin{lemma}\label{in:B}
\leavevmode\pdfbookmark[3]{Lemma \ref{in:B}. Ordered sparse pairs}{compression2}%
Let $p$ be an integer with $1\le p\le\sigma^2$ and let $d\sigma\ge b_1\ge\cdots\ge b_p\ge\sigma$.
Let $S_i,T_i$ be sets of points and hyperplanes in $\PG(d,q)$, respectively, satisfying
\[
\begin{aligned}
 \log|S_i|&=(d+1)\sigma-b_i+O(K), & \log|T_i|&=b_i+O(K) &&\mbox{for }1\le i\le p,\\
 S_i&\subseteq\mathcal L(T_j), & T_j&\subseteq\mathcal L(S_i) &&\mbox{for }1\le i\le j\le p.
\end{aligned}
\]
Then we can specify a single random set $\mathcal D$ of at most $q^de^{CP}$ flags using at most
$CqP(\sigma+pP)$ bits so that, for each $i\in[p]$ and each fixed flag $(x,y)$,
\[
 x\in\bigcap_{j=i}^p\mathcal L(T_j),\quad y\in\bigcap_{j=1}^i\mathcal L(S_j)
 \quad\Longrightarrow\quad
 \Prob\bigl((x,y)\notin\mathcal D\bigr)\le C\sigma^{-88}.
\]
\end{lemma}

The \dn{sparse-pairs}{sparse-pair argument} in~\cite{D} gives Lemma~\ref{in:A} in our
parameter range. Taking the row-length constant sufficiently large allows us to include
encoding failures in the pointwise error bound. The estimate for
\dn{ordered}{ordered sparse pairs} in the same reference, together with Lemma~\ref{in:A}
and an interval decomposition, yields Lemma~\ref{in:B}. For completeness, we derive both
covering lemmas in Section~\ref{sec:geored} from two geometric lemmas proved in
Appendices~\ref{ap:geometry} and~\ref{ap:ordered}.

In an open band, applying Lemma~\ref{in:A} separately to $p$ pairs gives a bound of $O_d(pqP\sigma)$ bits.
Lemma~\ref{in:B} uses their order to describe a single set of flags in $O_d(qP(\sigma+pP))$ bits.

\begin{lemma}\label{lem:open}
\leavevmode\pdfbookmark[3]{Lemma \ref{lem:open}. Open bands}{compression4}%
In an open band there is a random set $\mathcal D$ of flags taking at most
$\exp\{O(kD/\lambda^{10})\}$ values over all inputs for each fixed choice of the public tables. It satisfies
\[
 |\mathcal D|\le q^de^{O(P)},\qquad
 \E|\{j\in\mathcal T:X_j\notin\mathcal D\}|=O(k/\log\sigma).
\]
\end{lemma}
\begin{proof}
Apply the \hyperlink{sampling}{sampling observation} to both marginals of $\nu_i$ with respective means $m_{\rm s}=A_i e^{-7K}/4$ and $B_i e^{-7K}/4$. The cutoffs and band margins give the atom bounds and $m_{\rm s}\ge qe^{3K}/4\ge qe^{2K}$ for large $q$. Fix successful samples $S_i,T_i$, so $\log|S_i|=(d+1)\sigma-u_i+O(K)$ and $\log|T_i|=u_i+O(K)$.
For $i<j$, the retention tests ensure that each point of $S_i$ meets an $O(1/(q\lambda))$ fraction of $T_j$
and conversely. The same bounds hold for targets against earlier $S_i$ and later $T_j$ in other
blocks. Thus~\eqref{eq:variance} gives $|S_i||T_j|=O(q^{d+1})$ for $i<j$, so $u_j\le u_i+O(K)$.

To apply Lemma~\ref{in:B}, index usable blocks by their representatives. If a group starts at $f$, begin the next at
the first $j>f$ with $u_j<u_f-K$. Within each group $u_f-K\le u_j\le u_f+O(K)$.
Successive initial labels in $[\sigma,d\sigma]$ drop by more than $K$, giving $O_d(\sigma/K)$ groups.

Discard targets in each group's first and last blocks at total cost $O_d(T\sigma/K)$.
For each group $i$ of at least three blocks, take its first and last donors $f_i,\ell_i$.
The pair $(S_{f_i},T_{\ell_i})$ has the required sizes for label $u_{f_i}$ since $u_{\ell_i}=u_{f_i}+O(K)$.
For $i\le j$ we have $f_i<\ell_j$, even when $i=j$. Each remaining target in group $i$ lies strictly
between $f_i$ and $\ell_i$, so all incidence bounds in Lemma~\ref{in:B} hold.

Apply Lemma~\ref{in:B} to these $p=O_d(\sigma/K)$ pairs, taking $\mathcal D=\varnothing$ if $p=0$.
The expected loss is $O_d(T\sigma/K+k\sigma^{-88})=O(k/\log\sigma)$.
The set has size at most $q^de^{O(P)}$ and its description costs
$O_d(qP(\sigma+P\sigma/K))=O_d(kD/\lambda^{10})$ bits, as required.
\end{proof}
In the remaining classes forward hits can be frequent. Consistency requires a matching reverse
hit, so we test for both at once. For rare forward hits in integer bands we use Lemma~\ref{in:A}.
\begin{lemma}\label{lem:integer}
\leavevmode\pdfbookmark[3]{Lemma \ref{lem:integer}. Integer bands and high ranks}{compression5}%
In an integer band or a high-rank class there is a random set $\mathcal D$ of flags taking at most
$\exp\{O(qP\sigma)\}$ values over all inputs for each fixed choice of the public tables. It satisfies
\[
 |\mathcal D|\le q^de^{O(K)},\qquad
 \E|\{j\in\mathcal T:X_j\notin\mathcal D\}|=O(k/\log\sigma).
\]
\end{lemma}
\begin{proof}
If no block is usable, take $\mathcal D=\varnothing$. At high rank take the first usable representative as donor.
In the integer band indexed by $r_0$, take the first usable representative for $r_0=1$, the last for $r_0=d$, and both otherwise.
Discard the donor blocks at a cost of at most $8T$ slots.
If no usable block remains, take $\mathcal D=\varnothing$.
In an integer band put $r=r_0$ for a donor preceding the targets. For a donor following them, reverse the order, exchange sides and put $r=d+1-r_0$.
In either orientation set $\alpha=d+1-r$. At high rank keep the scan ranks $r,r'$ and set $\alpha=r'$.
The marginal atoms of $\nu_i$ are bounded by $q^{-\alpha}e^{O(K)}$ and $q^{-r}e^{O(K)}$.
At each target slot $v$, the same bounds hold for the restriction of $\mu_v$ to retained flags, without renormalisation.

For a donor flag $(x,b)\sim\nu_i$ and any point--hyperplane pair $(c,y)$ put
\[
 p_1(y)=\nu_i(x\perp y),\qquad p_2(c)=\nu_i(c\perp b),\qquad p_{11}(c,y)=\nu_i(x\perp y,\ c\perp b).
\]
Suppress the arguments and discard targets with $\max(p_1,p_2)>q^{-1/4}$ or $p_1-p_{11}>1/(2q\lambda)$.
By~\eqref{eq:variance}, at most $O(q^{d-1/2-\alpha}e^{O(K)})$ hyperplanes have
$p_1>q^{-1/4}$, since $\pi_d=O(1/q)$. Each carries retained target mass at most
$q^{-r}e^{O(K)}$. Including the dual estimate for $p_2$, the first test costs
$O(q^{d-1/2-\alpha-r}e^{O(K)})$ mass per slot.
The second costs $O(q\lambda I_v)$, since $p_1-p_{11}$ is the conflict probability and
$\E_{\mu_v}(p_1-p_{11})\le I_v/0.9$ by the product-law bound and $\nu_i\le\mu_i/0.9$.
Since the history fixes at most two donors, \eqref{eq:round} gives
$O(k/\log\sigma)$ expected losses.

A remaining target with $p_1\ge1/(q\lambda)$ is a frequent hit for this donor, so $p_{11}\ge1/(2q\lambda)$.
Following Chen~\cite{Ch}, we draw $T$ independent flags from each donor law $\nu_i$, independently of the targets given $\theta$.
Record them in $O(qP\sigma)$ bits and test all flags with the same sample.
Hats denote empirical frequencies. Admit a flag if $\max(\widehat p_1,\widehat p_2)\le2q^{-1/4}$ and $\widehat p_{11}\ge1/(4q\lambda)$.
By Chernoff each fixed frequent hit is missed with probability at most $e^{-cK}=o(1/\log\sigma)$ since $T/(q\lambda)\ge K\ge\log\sigma$.

View $\nu_i$ as a matrix on point--hyperplane pairs, zero on nonincident pairs. Put $M_0=M-\pi_dJ$ and $\Delta_{cy}=p_{11}-\pi_d(p_1+p_2)+\pi_d^2$. The incidence identity in Section~\ref{sec:hosts} and the flag atom bound give, in the Frobenius norm,
\[
 \sum_{c,y} \Delta_{cy}^2=\|M_0\nu_i^{\mathsf T}M_0\|_{\mathrm F}^2
 \le q^{2d-2}\|\nu_i\|_{\mathrm F}^2\le q^{d-2}e^{O(K)} .
\]
If $\max(p_1,p_2)>4q^{-1/4}$ the acceptance probability is at most $q^{-3d}$.
Otherwise $qp_{11}\le q|\Delta_{cy}|+8q^{-1/4}$. Put $m=T/(4q\lambda)\ge K/4$. By the binomial tail bound
the acceptance probability is at most
\[
 \min\{1,(4eq\lambda p_{11})^m\}
 \le (8eq\lambda |\Delta_{cy}|)^2+(64e\lambda q^{-1/4})^m
 \le (8eq\lambda \Delta_{cy})^2+q^{-3d},
\]
where we bound a sum by twice its larger term and use $m\ge K/4\to\infty$ and $\log(64e\lambda)=o(\sigma)$.
The expected number admitted is at most $C(q^{-d}+q^2\lambda^2\sum_{c,y}\Delta_{cy}^2)\le q^de^{LK}$.
Fix $L$ large enough here and in both marginal atom bounds above.
Abort above $q^de^{(L+2)K}$. By Markov the abort probability is at most $e^{-2K}$.

For targets with no frequent hit, consider $T_0=\{y:p_1(y)<1/(q\lambda)\}$ for each donor.
By~\eqref{eq:variance}, $|T_0|\le q^{d+1-\alpha}e^{O(K)}$. At high rank $\alpha+r>d+1$,
so discarding $T_0$ costs at most $q^{-1+o(1)}$ retained mass per slot. In an integer band
discard $T_0$ if $|T_0|<q^re^{-(L+2)K}$. The discarded mass is at most $|T_0|q^{-r}e^{LK}\le e^{-2K}$.

Otherwise $\alpha=d+1-r\ge2$ in the chosen orientation. Apply the
\hyperlink{sampling}{sampling observation} to the first marginal of $\nu_i$
with mean $m_{\rm s}=q^\alpha e^{-(L+2)K}$. Then $m_{\rm s}\ge qe^{2K}$ since $K=o(\sigma)$, and every atom is at most $1/m_{\rm s}$.
This gives a set $S_0$ with $|S_0||T_0|\ge q^{d+1}e^{-O(K)}$ and each $y\in T_0$ incident
with an $O(1/(q\lambda))$ fraction of $S_0$. Apply Lemma~\ref{in:A} to $(S_0,T_0)$ in the full domains.
In $O(qP\sigma)$ bits we obtain a second-coordinate set of size
$O(q^{d+1}/|S_0|)=q^re^{O(K)}$ missing each fixed $y\in T_0$ with probability at most $\sigma^{-100}$.

Return to the original coordinates and take the union of the empirical acceptance sets.
In an integer band, if no required $T_0$ was discarded, add all flags whose second endpoint
in each donor's orientation belongs to the corresponding set from Lemma~\ref{in:A}.
Use the full domain on any untested side. In the original coordinates the two sets have sizes
at most $q^{d+1-r_0}e^{O(K)}$ and $q^{r_0}e^{O(K)}$, respectively.
By~\eqref{eq:variance} this adds at most $q^de^{O(K)}$ flags.

The union $\mathcal D$ has at most three parts. Misses and aborts cost a further $o(k/\log\sigma)$ slots in expectation.
Samples, orientations, test choices and records of Lemma~\ref{in:A} specify $\mathcal D$ in $O(qP\sigma)$ bits.
\end{proof}

\subsection{Proofs of Propositions~\ref{prop:local} and~\ref{prop:tail}}

\begin{proof}[Proof of Proposition~\ref{prop:local}]
\leavevmode\pdfbookmark[3]{Proof of Proposition \ref{prop:local}}{compression6}%
For each class and pass, start at $\theta_0$ and apply Lemma~\ref{lem:usable}, then Lemma~\ref{lem:open} or~\ref{lem:integer}.
Each slot in a full block is a target once. The $O_d(1)$ sets have a union of size $q^de^{O(P)}$
that misses $O(k/\log\sigma)$ slots in expectation, including marks and incomplete blocks.
Fix a realisation of the public tables for which this mean loss does not increase.
The decoder now uses only the record and previously decoded data.
In particular, it needs no further information about $\theta$, the supports or the conditional laws.
Since $qP\sigma=O(kD/\lambda^{11})$, the records specify a single family of at most
$\exp\{O(kD/\lambda^{10})\}$ possible unions, common to all inputs.
For each $X$, choose a member $\mathcal D(X)$ of this family covering the most entries of $X$,
breaking ties in a fixed order. This choice depends only on $X$ and cannot increase the loss.
\end{proof}

\begin{proof}[Proof of Proposition~\ref{prop:tail}]
\leavevmode\pdfbookmark[3]{Proof of Proposition \ref{prop:tail}}{complete-tail}%
We return to the $k$ rows chosen after~\eqref{eq:parameters}. Following~\cite{D}, we repeat the scans,
starting with $D_0=d\sigma/\kappa$ and the empty message.
By nonnegativity in~\eqref{eq:joint}, apply Proposition~\ref{prop:local} to each column $i\in F$ with $L_0=C_{a,d}$, $U_0=\mathcal U_i$ and the common history $\theta_0$, obtaining $\mathcal D_i$. Keep in order the $n'$ rows whose entry in each column $i\in F$ lies
in $\mathcal D_i$. Summing the expected losses over columns gives $\E(n-n')=O_{a,d}(k/\log\sigma)$.
If $n'<k/2$, reset permanently to the empty array.

Lemma~\ref{lem:entropy} still applies to the surviving subsequence. The next scans need only the relative order,
so the new message records the length after any reset and the sets $\mathcal D_i$. Put $D'=\max\{1,D/\lambda\}$.
By Proposition~\ref{prop:local} the message entropy is at most
\[
 \log(k+1)+\sum_{i\in F}H(\mathcal D_i)
 \le \log(k+1)+O_{a,d}(kD/\lambda^{10})=o(kD').
\]
Each slot in column $i$ has domain $\mathcal D_i$ of size at most $q^de^{O(P)}\le q^de^{\kappa D'}$
since $P=\kappa D/\lambda^{11}$. Thus both hypotheses on the message hold at the next step.
Starting from $D_0\to\infty$, we reach $1$ in $O(1+\log D_0/\log\lambda)=o(\log\sigma)$ steps.
At step $s$, let $n_s$ be the initial length and $n_s'$ the length after deletion but before
any reset. A reset occurs at most once and discards fewer rows than have already been deleted.
Thus the final length $n$ satisfies
\[
 k-n\le 2\sum_s(n_s-n_s')
\]
on every outcome. Taking expectations gives $\E n=k-o(k)$, and $n\in\{0\}\cup[k/2,k]$.
After a final scan, dropping the deficits in~\eqref{eq:joint} gives $(\E n)\log\lambda=O_{a,d}(k)$,
a contradiction.
\end{proof}

\section{Proof of Theorem~\ref{thm:main}}\label{sec:lower}
Proposition~\ref{prop:tail} bounds the size of a common independent set. In dimension $d$ we can only
exclude $K_{d+1}$ in each flag graph. We adapt the \dn{flag-obstruction}{restriction argument}
of~\cite{D} to exclude $K_{r_i}$ in column $i$.

For any prime power $q$, let $U$ be a subspace of projective dimension $u-1$ in $\PG(d,q)$,
where $2\le u\le d+1$. Retain $(x,H)$ if $x\in U$ and $U\nsubseteq H$. Replacing $H$ by $H\cap U$ preserves
all incidences and nonincidences among the retained flags. For $u=2$ the resulting graph
is edgeless since $H\cap U=\{x\}$.

By symmetry, the probability that a fixed flag survives a uniform choice of $U$ equals
the fraction of flags retained by a fixed $U$. Counting points and hyperplanes gives
\begin{equation}\label{eq:quotient}
 \Prob(x\in U,\ U\nsubseteq H)
 =\frac{q^u-1}{q^{d+1}-1}\left(1-\frac{q^{d+1-u}-1}{q^d-1}\right)=\Theta(q^{u-d-1}).
\end{equation}

\begin{proof}[Proof of Theorem~\ref{thm:main}]
\leavevmode\pdfbookmark[2]{Proof of Theorem \ref{thm:main}}{proof-main}%
We prove the lower bounds in~\eqref{eq:main} and~\eqref{eq:restricted} together.
Fix $F_5\subseteq F\subseteq[h]$ and the constant $C\ge1$ in Proposition~\ref{prop:tail}. By Bertrand's postulate choose a prime
$q\in[x,2x]$ with $x=t/(2C\log t\,\log\log t)$. Then $CR_q\le t$, $R_q=\Theta(t)$ and $Q=\Theta(t/\log t)$.
The proposition gives an array with no consistent $t$-set.

In each column $i\in F$ choose a uniform subspace of projective dimension $r_i-1$ independently.
The $X$ surviving rows give an admissible family since adjacencies are preserved and each restricted column is $K_{r_i}$-free.
By~\eqref{eq:quotient} with $u=r_i$, $\E X=N\prod_{i\in F}\Theta(q^{r_i-d-1})$. Hence
\[
 M_F(\rr,t)\ge \E X
 =\Theta\!\left(R_q Q^{S-B}\prod_{i\in F} q^{r_i-2}\right)
 =\Theta\!\left(\frac{t^{S+1}}{(\log t)^S(\log\log t)^B}\right).
\]
Taking $F=F_5$ gives the lower bound in~\eqref{eq:main} since $M_{F_5}(\rr,t)<R(\rr,t)$.

We include a proof of the upper bound of He and Wigderson~\cite{HW} since we will need the
edge and triangle estimates in Section~\ref{sec:upper}. We first recall a form of the Ajtai--Koml\'os--Szemer\'edi bound.
For an absolute $c_{\rm A}>0$, any $m$-vertex graph $G$ of average degree at most $D$ with $T(G)$ triangles satisfies
\begin{equation}\label{eq:sparsegraph}
 1\le A\le D,\qquad T(G)\le mD^2/A
 \quad\Longrightarrow\quad \alpha(G)\ge c_{\rm A}(m/D)\log(2A).
\end{equation}
Sample vertices independently with probability $p=\sqrt A/(2D)$. In the induced subgraph delete
all vertices of degree greater than $2\sqrt A$, then one vertex from each remaining triangle. The
expected degree sum is at most $p^2mD$, so we delete at most $p^2mD/(2\sqrt A)+p^3T(G)\le pm/2$
vertices in expectation.
Thus some triangle-free induced subgraph has at least $pm/2$ vertices and maximum degree at
most $2\sqrt A$. The triangle-free bound~\cite{AKS,Alon} gives $\alpha(G)\ge c_1(pm/\sqrt A)\log(2A)$ for an absolute $c_1>0$. Thus~\eqref{eq:sparsegraph} holds with $c_{\rm A}=c_1/2$.

We induct on $S$, giving colour $i$ weight $r_i-2$ and omitting colours of weight zero.
For $S=0$ the Ramsey number is $t$.
Otherwise let $G=\bigcup_iG_i$ on $m$ vertices satisfy $\omega(G_i)<r_i$ and
$\alpha(G)<t$. Give each edge one available colour. In a colour-$i$ neighbourhood we may reduce $r_i$
by one. Induction then bounds every degree, and hence the average $D=2e(G)/m$, by $O(t(t/\log t)^{S-1})$.

Following Andrades, Campos and Morris~\cite{ACM}, group the common neighbours $x$ of each edge
$uv$ by the colours $i,j$ of $ux,vx$. Count a group if $i\ne j$ or $uvx$ is monochromatic. This counts
every triangle since a nonmonochromatic triangle has two incident edges of different colours.
If $i\ne j$, extending cliques by $u$ or $v$ reduces $r_i,r_j$ by one each. Otherwise both endpoints
extend a colour-$i$ clique, reducing $r_i$ by two (the group is empty for $r_i=3$). For $S\ge2$,
induction at weight $S-2$ bounds each group counted by $O(t^{S-1})$, so $T(G)=O(e(G)t^{S-1})$.
For $S=1$, $T(G)=0$.

Put $D_*=\max\{D,t^{S-1/2}\}$. Then
$T(G)=O(mD_*^2/\sqrt t)=o(mD_*^2/t^{1/3})$.
Since $t^{1/3}\le D_*$ and $\alpha(G)<t$, applying~\eqref{eq:sparsegraph} with $D_*$ and $A=t^{1/3}$ gives
\[
 m\le (3/c_{\rm A})(t/\log t)D_*=O\bigl(t(t/\log t)^S\bigr). \qedhere
\]
\end{proof}

\section{Proof of Theorem~\ref{thm:flags}}\label{sec:upper}
For any $F\subseteq[h]$ put $B=\sum_{i\in F}(r_i-2)$ and $R_0=R((r_i)_{i\notin F},t)$, with $R_0=t$ if $F=[h]$.
In an admissible family on $n$ vertices, restrict the colours in $F$ to independent uniform lines.
They become edgeless, leaving at most $R_0-1$ vertices. By~\eqref{eq:quotient} with $u=2$,
$n/(R_0-1)\le C\prod_{i\in F}q_i^{r_i-2}$. Put $Q_*=t/(\log t\,\log\log t)$, so $q=\Theta(Q_*)$ in Section~\ref{sec:lower}.

In the next proposition and its proof, replace the cutoff $t^{7/4}$ for nonprime field orders by
$t^2/(\log t)^{2+\varepsilon}$ in the definitions of both admissibility and $M_F$. Here $\varepsilon>0$ is fixed and constants may depend on $\varepsilon$.

\begin{proposition}\label{prop:all}
\leavevmode\pdfbookmark[2]{Proposition \ref{prop:all}}{flag-upper-bound}%
For every $F\subseteq[h]$,
\begin{equation}\label{eq:residual}
 M_F(\rr,t)\le C(R_0-1)Q_*^B.
\end{equation}
Moreover, for fixed $\eta>0$, every admissible representation on $n$ vertices satisfies
\[
 n\ge\eta(R_0-1)Q_*^B \quad\Longrightarrow\quad
 q_i=\Theta_\eta(Q_*)\quad\mbox{for all }i\in F.
\]
\end{proposition}

Suppose $n\ge \eta(R_0-1)Q_*^B$ and fix $i\in F$. In the order of colour $i$, passing to the earlier
neighbours of a vertex in one colour lowers either the dimension of colour $i$ or a forbidden
clique size in another colour. Once colour $i$ has been reduced to the plane,
an edge-density estimate allows us to eliminate the remaining colours. We then use
multiplicity bounds and backward selection to show that $q_i=O_\varepsilon(Q_*)$.

To find large neighbourhoods, consider $G=\bigcup_iG_i$ with $\omega(G_i)<r_i$ and total weight $w=\sum_i(r_i-2)\ge1$
on $m\ge\tfrac12 t^{w+1-1/100}$ vertices with
$\alpha(G)<t$. By Section~\ref{sec:lower}, the average degree $D=2e(G)/m$
satisfies $\max\{D,t^{w-1/2}\}\ge(c_{\rm A}/3)m\log t/t$. Since $t^{w-1/2}=o(m\log t/t)$, the maximum equals $D$ for large $t$.
Using also $D=O(t^w)$ and $T(G)=O(e(G)t^{w-1})$, we obtain
\begin{equation}\label{eq:density}
 e(G)\ge c_{\rm E}m^2\log t/t,\qquad T(G)\le Cmt^{2w-1}\le m^3/t^{5/2}.
\end{equation}
Here $c_{\rm E}=c_{\rm A}/6$ and $Cmt^{2w-1}/(m^3/t^{5/2})\le4Ct^{-0.48}$ by the lower bound on $m$.

For a point and a line chosen independently with laws $p,v$, the incidence probability is $\iota=\sum_z p_z\sum_{\ell\ni z}v_\ell$. Cauchy--Schwarz and uniqueness of line intersections give
\begin{equation}\label{eq:linebound}
 \iota^2\le\sum_z p_z\Big(\sum_{\ell\ni z}v_\ell\Big)^2
 \le \max_z p_z+\iota\max_\ell v_\ell .
\end{equation}
Indeed, the diagonal terms sum to $\sum_z p_z\sum_{\ell\ni z}v_\ell^2\le\iota\max_\ell v_\ell$.

To allow for losses in taking neighbourhoods, put $Z=(\log t)^{\min\{\varepsilon,1\}/8}$.

\begin{lemma}\label{lem:plane}
\leavevmode\pdfbookmark[2]{Lemma \ref{lem:plane}. Edge density and fibre multiplicities}{flag-fibres}%
Let $G_0$ be a subgraph of an ordered flag graph on $n$ positions in a projective plane.
For each point or line $z$, let $m_z$ count the positions with endpoint $z$.
Let $H$ be the union of the other colour graphs $G_i$, with $\omega(G_i)<r_i$ and
$s=\sum_i(r_i-2)$. If $\alpha(G_0\cup H)<t$, then for some $c_{\rm H}>0$,
\[
\begin{aligned}
 s\ge1,\quad n\ge t^{s+2-1/100}
 &\quad\Longrightarrow\quad e(H)\ge c_{\rm H}n^2\log t/t,\\
 s=0,\quad n\ge t^2/(Z\log t)
 &\quad\Longrightarrow\quad \sum_{z:\,m_z>Z^2\log t}m_z=o(n).
\end{aligned}
\]
\end{lemma}
\begin{proof}
Following~\cite{D}, we group positions into fibres by point or line.
Each fibre is independent in $G_0$. For large $t$, its size is below $t$ if $s=0$ and at most
$t^{s+1}$ by~\eqref{eq:main} otherwise.
Set $a=t^{1/20}$ if $s\ge1$ and $a=Z^{1/4}$ otherwise.
Call a fibre heavy if its size exceeds $m_*=(t^{s+2}a^4/n)^{s+1}$.

If $s\ge1$ and heavy fibres cover less than half the positions, the rest span
$O(n^2\sqrt{m_*/n})=o(n^2/t)$ edges of $G_0$ by \eqref{eq:linebound}, since
$m_*\le t^{(s+1)/4}$. Apply \eqref{eq:density} with $w=s+1$ to the union on the remaining positions to obtain the claim.
In the remaining cases, by duality and reversal, we may assume that heavy point fibres cover $L$ positions
and heavy line fibres at most $L$. If $s\ge1$, then $L\ge n/4$. If $s=0$, the sum in the
lemma is at most $2L$ since $m_*\le Z^2\log t$. We may assume $L>0$.

In each heavy point fibre take disjoint independent sets of $H$, called blocks, until they
cover at least half the fibre. For $s=0$ take the whole fibre. Otherwise~\eqref{eq:main}
gives a block of size $\Omega(m_z^{1/(s+1)})$ at each step, since at least $m_z/2$ positions
remain. Thus the number of blocks at $z$ is $k_z=O(m_z^{s/(s+1)})$, with $k_z=0$ elsewhere.
Since $m_*<m_z\le t^{s+1}$ on heavy fibres,
\[
 \max_z k_z=O(t^s),\qquad
 k_{\rm tot}:=\sum_z k_z=O(nm_*^{-1/(s+1)})=O\!\left(\frac{n^2}{t^{s+2}a^4}\right).
\]

Apply~\eqref{eq:linebound} with $p_z=k_z/k_{\rm tot}$ and $v_\ell=m_\ell/n$.
Since $\iota\le\sqrt{\max_z p_z}+\max_\ell v_\ell$, the number of block--position pairs with the block's point on the position's line is
\[
 nk_{\rm tot}\iota=O\bigl(n\sqrt{k_{\rm tot}t^s}+k_{\rm tot}t^{s+1}\bigr)=O\bigl(n^2/(ta^2)\bigr).
\]
Select blocks independently with probability $\rho=ta/n$. Delete each selected position whose line
contains the point of another selected block, losing at most $\rho^2 nk_{\rm tot}\iota=O(t)$ positions in expectation.
All remaining edges lie in $H$ and join distinct blocks. If $s=0$, the remaining
positions are independent and their expected number lies between $\rho L-O(t)$ and $t$. Hence $L=O(n/a)=o(n)$, as required.

Let $s\ge1$. Delete one vertex from each remaining triangle. Each meets three blocks, so by~\eqref{eq:density} the expected loss is at most
$\rho^3T(G_0\cup H)\le a^3\sqrt t=o(t)$. The resulting graph $G'$ on $X$ vertices satisfies
\[
 ta/12\le \rho L/2-O(t)\le\E X\le ta,\qquad \E e(G')\le\rho^2e(H).
\]
Since $G'$ is triangle-free and $\alpha(G')<t$, applying~\eqref{eq:sparsegraph}
with $A=a$ and $D=a+2e(G')/X$ for $X>0$ gives \mbox{$c_{\rm A}X^2\log(2a)/t\le aX+2e(G')$},
which also holds for $X=0$. Hence, by $\E X^2\ge(\E X)^2$,
\[
 (c_{\rm A}/144)ta^2\log(2a)\le ta^2+2\rho^2e(H).
\]
Since $\log(2a)\ge(\log t)/20$, we may take $c_{\rm H}=c_{\rm A}/11520$ for large $t$,
also in the light case.
\end{proof}

\begin{lemma}\label{lem:planarfield}
\leavevmode\pdfbookmark[2]{Lemma \ref{lem:planarfield}. The field order in the plane}{flag-field-order}%
Let $q$ be prime or of the form $p^e\le t^2/(\log t)^{2+\varepsilon}$ with $p$ prime and $e\ge2$.
If an ordered flag graph in $\PG(2,q)$ on at least $t^2/(Z\log t)$ positions
has independence number less than $t$, then $q=O_\varepsilon(Q_*)$.
\end{lemma}
\begin{proof}
As in~\cite{D}, we use \dn{field-sizes}{incidence bounds} and \dn{flag-obstruction}{backward selection}. Assume $q>t/(\log t)^2$ and
retain $n=\lceil t^2/(Z\log t)\rceil$ positions. Lemma~\ref{lem:plane} leaves $m\sim n$ positions of multiplicities at most
$Z^2\log t=q^{o(1)}$. By~\eqref{eq:density} the edges give $\Omega(m^2\log t/t)$ incidences counted with multiplicity.

For $q\le t^2/(\log t)^{2+\varepsilon}$ the sum of squared multiplicities on either side
is at most $mZ^2\log t$. Thus \eqref{eq:variance} and Cauchy--Schwarz bound the count by
$m^2/q+\sqrt q\,mZ^2\log t\le m^2/q+O(m^2\log t/(tZ))$ since $\sqrt q\le t/(Z^4\log t)$.
Otherwise $q$ is prime and $m^{11}\le t^{22}=o(q^{15})$.
Since $q^2>m$, enlarge the affine supports to $m$ distinct points and $m$ distinct lines.
Stevens and de Zeeuw~\cite{SdZ} give $O(m^{22/15})$ incidences. The line at infinity contributes at most $m$ more,
and the projective closure of each affine line meets it once. Since $m=t^{2+o(1)}$, restoring multiplicities
gives at most $C(Z^2\log t)^2m^{22/15}=t^{44/15+o(1)}=o(m^2\log t/t)$ incidences, a contradiction. Thus $q=O(t/\log t)$ and $\log q\sim\log t$. Hence $m\ge cq^2\log t/Z\ge q^2Z$ for large $t$.

To gain the factor $\log\log t$, we select $\Omega(q\log q)$ positions from each of
$b=\lfloor\log Z/(2\log 4)\rfloor=\Theta_\varepsilon(\log\log t)$ nearly equal consecutive intervals. We work from last to first,
numbering the intervals in this order, so new points need only avoid previously selected lines.
In interval $i$ take one group of $u_i=4^{b-i}\le\sqrt Z$ positions on each line
occurring at least $u_i$ times in that interval. Other lines account for $O(q^2u_i)=o(m/b)$
positions, so the multiplicity bound gives at least $q^{2-o(1)}$ groups per interval.

At step $i$ let $M_j$, $j\ge i$, count the groups in interval $j$ whose points
avoid all previously selected lines. Fix $0<\gamma<\min\{0.01,c_{\rm A}/100\}$. In this step
we select at least $\gamma q\log q/(4u_i)$ such groups in interval $i$ with no
cross-incidences, retaining at least $M_j q^{-3\gamma 2^{i-j}}$ groups for each $j>i$.
For each fixed $j$, $\sum_{a=1}^{j-1}2^{a-j}<1$, so $M_j\ge q^{2-o(1)-3\gamma}\ge q^{1.9}$ up to step $j$.

Exclude from the candidates in interval $i$ lines containing more than $2u_jM_j/q$
of the $u_jM_j$ point occurrences for some $j\ge i$. By \eqref{eq:variance} at most
$q^{3+o(1)}/(u_jM_j)$ lines are excluded per $j$.
On the remaining $\widetilde M_i\sim M_i$ groups join two if a point of either lies on the other's
line. The average degree is at most $4u_iM_i/q\le D:=10u_i\widetilde M_i/q$.
Counting lines through its points and point occurrences on its line gives each
group at most $(q+1)(u_i+Z^2\log t)=q^{1+o(1)}$ neighbours.
For a neighbourhood of size $r>0$, apply \eqref{eq:linebound} to its $ru_i$ point
occurrences and $r$ distinct lines. This bounds the induced edge count by
$u_i r^2\iota\le q^{o(1)}r^{3/2}\le q^{3/2+o(1)}$.
Thus there are at most $\widetilde M_iD^2/q^{1/10}$ triangles since $D\ge q^{0.9}$.
By~\eqref{eq:sparsegraph} with $A=q^{1/10}$ the independence number is at least
$c_{\rm A}(\widetilde M_i/D)\log(2A)\ge(c_{\rm A}/100)q\log q/u_i$. Take $k=\lfloor\gamma q\log q/u_i\rfloor$ independent groups.

We use a weighted product to control all intervals $j>i$ simultaneously.
Keep each of the $k$ groups independently with probability $1/2$. For $j>i$ let $M'_j$ count the
survivors among the $M_j$ groups. A group $g$ meeting $r_g$ of the $k$ lines survives with probability $2^{-r_g}$. By the exclusions the mean of $r_g$ over these $M_j$ groups is at most $2ku_j/q$, so Jensen's inequality gives
$\E(M'_j/M_j)\ge 2^{-2ku_j/q}$. Any list of groups, repetitions allowed, survives with probability
at least the product of the individual probabilities, since only the union of the corresponding
line sets must be discarded. Expanding in survival indicators and using $\sum_{j>i}2^{j-i}u_j\le u_i$ gives
\[
 \E\prod_{j>i}(M'_j/M_j)^{2^{j-i}}
 \ge \prod_{j>i}\big[\E(M'_j/M_j)\big]^{2^{j-i}}
 \ge 2^{-2ku_i/q}\ge q^{-2\gamma}.
\]
Fewer than $k/3$ groups are kept with probability $e^{-\Omega(k)}=o(q^{-2\gamma})$.
Thus some choice has product at least $q^{-3\gamma}$ and keeps at least $k/3\ge\gamma q\log q/(4u_i)$ groups for large $q$.
As each factor is at most one, $M'_j\ge M_jq^{-3\gamma 2^{i-j}}$ for every $j>i$.

Within each interval the selected groups have no cross-incidences and each lies on one line.
For selected positions $u<v$ in different intervals, the interval containing $v$ was processed first,
so $x_u\notin H_v$. Thus the selected positions are independent and
$t>b\gamma q\log q/4\ge c_\varepsilon q\log t\,\log\log t$.
\end{proof}

\begin{proof}[Proof of Proposition~\ref{prop:all}]
\leavevmode\pdfbookmark[2]{Proof of Proposition \ref{prop:all}}{flag-upper-proof}%
Taking $\varepsilon=1$ covers the original cutoff $t^{7/4}$ for large $t$.
Fix $\eta>0$ and an arbitrary admissible representation of a family on
$n\ge\eta(R_0-1)Q_*^B$ vertices. It suffices to show $q_i=O_\varepsilon(Q_*)$ for all $i\in F$
and $t$ large in terms of $\rr,\eta,\varepsilon$. The bound on $n/(R_0-1)$ then
gives~\eqref{eq:residual} for $\eta=1$ and forces $q_i=\Omega_{\eta,\varepsilon}(Q_*)$
since all exponents are positive.

Fix $i\in F$ and ignore the flag restrictions on other colours. Let $m$ be the current number of vertices,
$d$ the current projective dimension of colour $i$ and $w$ the total weight, counting $d-1$ for colour $i$.
Initially $m=n$, $d=r_i-1$, $w=S$ and
$n\ge c\eta tQ_*^S$ since $R_0-1=\Omega(tQ_*^{S-B})$ by~\eqref{eq:main} or the convention $R_0=t$.
Each step lowers $w$ by one, preserves $\alpha<t$ and retains a fraction at least $c_0\log t/t$,
where $c_0=\min\{1,c_{\rm E}/h,c_{\rm H}/h\}$ works for all remaining colour lists.
After $S-w$ steps we therefore have, for large $t$,
\[
 m\ge\frac{c\eta c_0^{S-w}}{(\log\log t)^S}\,t(t/\log t)^w
 \ge(t/Z)(t/\log t)^w\ge t^{w+1-1/100},
\]
since $(\log\log t)^S=o(Z)$. This verifies the size hypotheses inductively.

While $w>1$, choose a colour with at least $c_0m^2\log t/t$ edges by \eqref{eq:density}.
When $d=2$ choose one other than $i$ by Lemma~\ref{lem:plane}.
In the order of colour $i$, take at least $c_0m\log t/t$ earlier neighbours of some vertex~$v$ in the chosen colour. If this colour is $j\ne i$, reduce $r_j$ by one and
drop $j$ if $r_j$ reaches two. If the colour is $i$, we follow~\cite{D} and apply the restriction in
Section~\ref{sec:lower} with $U=H_v$. Indeed $x_u\in H_v$ and
$x_v\in H_v\setminus H_u$ for each such neighbour $u$, so this lowers $d$ by one.

At $w=1$ only colour $i$ remains, with $d=2$ and $m\ge t^2/(Z\log t)$. Completing it to
the full flag graph preserves $\alpha<t$, so Lemma~\ref{lem:planarfield} gives $q_i=O_\varepsilon(Q_*)$.
\end{proof}

For $F\supseteq F_5$, the construction in Section~\ref{sec:lower} and the upper bound in~\eqref{eq:main} for the remaining
colours give $M_F(\rr,t)=\Omega\bigl((R_0-1)Q_*^B\bigr)$. Thus by Proposition~\ref{prop:all},
for fixed $\eta>0$, every admissible representation of a family on $n\ge\eta M_F(\rr,t)$
vertices satisfies $q_i=\Theta_\eta(Q_*)$ for all $i\in F$. Without the field restriction,
scalar extension would preserve the flag graph while making $q_i$ arbitrarily large.

\begin{proof}[Proof of Theorem~\ref{thm:flags}]
\leavevmode\pdfbookmark[2]{Proof of Theorem \ref{thm:flags}}{proof-flags}%
For $F\supseteq F_5$ we have $r_i\in\{3,4\}$ for every $i\notin F$. Thus
$R_0-1=\Theta\bigl(t(t/\log t)^{S-B}\bigr)$ by~\eqref{eq:main} if $F\ne[h]$ and by $R_0=t$ otherwise.
Combining~\eqref{eq:residual} with the lower bound in Section~\ref{sec:lower} gives
$M_F(\rr,t)=\Theta\bigl((R_0-1)Q_*^B\bigr)=\Theta\bigl(t^{S+1}/((\log t)^S(\log\log t)^B)\bigr)$.
\end{proof}

\section{Proofs of the two covering lemmas}\label{sec:geored}
In proving Lemmas~\ref{in:A} and~\ref{in:B} we use the encoding conventions of
Section~\ref{sec:covering}, with a fresh public table for each call. Here and in the appendices
we keep the parameters in~\eqref{eq:parameters} and~\eqref{eq:scale} fixed as the dimension decreases.
In particular, $q$ is prime and
\[
 \lambda\le\log\log\sigma,\qquad \log\sigma\le K\le d\sigma/\lambda^{12},
 \qquad P=K\lambda=o(\sigma).
\]

\subsection{A single sparse pair}\label{sec:induction}

Let $2\le j\le d$ and suppose that the hypotheses of Lemma~\ref{in:A} hold in $\PG(j,q)$
with $d$ replaced by $j$.
Write $S=S_1$, $T=T_1$ and, by duality, assume $n=|S|\le|T|$. One bit specifies the
choice of side. We split the logarithm in the description length into $x+y$, where
\[
 x=\log(|U|/n),\qquad y=\log(|V|/|T|).
\]
Since $\log\sigma\le P$, the bound $O(qP(x+y+\log\sigma))$ in~\cite{D} also gives the
required description length.
For some $0\le b=O(K)$ and $0\le\tau=O(1/\lambda)$ we have
$q^{j+1}e^{-b}\le n|T|\le4q^{j+1}$ and $qe(S,T)\le\tau n|T|$.
The upper bound follows from~\eqref{eq:variance}, since
$(q\pi_j-\tau)\sqrt{n|T|}\le q^{(j+1)/2}$ and $q\pi_j-\tau\ge1/2$.

The main step is to cover a fixed proportion of the smaller set $S$. The following
estimate handles the low-dimensional cases needed for the induction. Its proof in
Appendix~\ref{ap:geometry} uses six independent batches of samples.

\begin{lemma}
\leavevmode\label{lem:lowdim}\pdfbookmark[3]{Lemma \ref{lem:lowdim}. A one-sided cover}{lowdim-cover}%
Under the above assumptions, suppose that $j\in\{2,3\}$ and
$n>100qP$. If $j=3$, assume also that $|S\cap\Pi|<0.02n$ for every plane $\Pi$.
Then $O(qP(x+1))$ bits suffice to specify a random set $W\subseteq U$ with
\[
 |W|\le ne^{CP},\qquad \Prob\bigl(|W\cap S|\ge n/100\bigr)\ge1-Ce^{-cq}.
\]
\end{lemma}

\begin{proof}[Proof of Lemma~\ref{in:A}]
\leavevmode\pdfbookmark[3]{Proof of Lemma \ref{in:A}}{proof-single}%
We argue by induction on $j$ for every fixed $C_*$. In lower dimensions we use
the full two-sided conclusion, since the smaller side may change under projection.

\smallskip\noindent\hypertarget{one-sided-reduction}{\textit{The one-sided reduction.}}
Following the \dn{sparse-pairs}{two tests} in~\cite{D}, we show that it suffices to specify
a set $W\subseteq U$ in $O(qP(x+y+P))$ bits such that, except with
probability $O(e^{-cq})$,
\[
 |W|\le ne^{O(P)},\qquad |W\cap S|\ge n/100.
\]
The encoder checks both bounds and signals failure by one bit if either fails.
Suppose they hold and put $X=W\cap S$. We use $X$ to obtain a set
$V'\subseteq V$ containing almost all of $T$, and then use $V'\cap T$ to recover almost all of $S$.

Take $\ell_y=\lceil2200q(y+\log\sigma)\rceil$ independent uniform samples from $X$
and admit points of $V$ hit fewer than $\ell_y/(5q)$ times.
For a point of hit rate at least $1/(2q)$, a Chernoff bound gives admission probability
at most $e^{-\ell_y/(20q)}$. The same bound holds for rejection at rate at most $1/(20q)$. In fact the Chernoff exponents in the two cases are at least
$0.09\ell_y/q$ and $(\log 4-1)\ell_y/(5q)$, respectively.
Since $\pi_j\ge3/(4q)$,~\eqref{eq:variance} gives at most $16q^{j+1}/|X|$ points of rate below $1/(2q)$,
and the expected number of other admissions is at most $|V|e^{-\ell_y/(20q)}\le |T|\sigma^{-110}$.
On $T$ the mean rate is at most $100\tau/q$, so the expected rejected fraction is at most $500\tau$.
Thus, by Markov's inequality, with probability at least $1-4\sigma^{-110}-50000\tau\ge0.9$,
the admitted set $V'$ has size at most $1601q^{j+1}/n$ and contains at least $0.99|T|$ points of $T$.

Accept the first public proposal from $W^{\ell_y}$ lying in $X^{\ell_y}$ and satisfying these bounds.
Each proposal succeeds with probability at least $0.9(|X|/|W|)^{\ell_y}$. For the reverse test take
$\ell_x=\lceil2200q(x+\log\sigma)\rceil$ and use fresh proposals from $(V')^{\ell_x}$.
Require all draws to lie in $V'\cap T$ and the admitted set $U'\subseteq U$ to satisfy
\[
 |U'|\le1601q^{j+1}/|T|,\qquad |U'\cap S|\ge0.99n.
\]
The preceding argument applies since $|V'\cap T|\ge0.99|T|$. As $|X|/|W|\ge e^{-O(P)}$
and $|V'\cap T|/|V'|\ge0.99n|T|/(1601q^{j+1})\ge e^{-O(K)}$, the two indices cost
$O(qP(x+y+\log\sigma))$ bits with failure probability $O(e^{-cq})$.

Each fixed $v\in V\cap\mathcal L(S)$ has hit rate at most $100C_*/(q\lambda)$ against $X$.
The same bound holds for $u\in U\cap\mathcal L(T)$ against $V'\cap T$. Both rates are at most
$1/(20q)$ for large $q$. Given the past and acceptance of some row, the first accepted row
has the law of independent uniform draws from the relevant part of the support conditioned on
the size and retention bounds, an event of probability at least $0.9$. Counting all failures,
and without conditioning on later success, the probability of missing a fixed eligible point is
at most $3e^{-\min\{\ell_x,\ell_y\}/(20q)}+O(e^{-cq})\le\sigma^{-100}$.
This proves the reduction.

\smallskip\noindent\textit{Induction on the dimension.}
It remains to construct $W$.
If $n\le100qP$, send $n$ and the index of $W=S$ among the $n$-subsets of $U$.
Since $\log\binom{|U|}{n}\le n(x+1)$, this costs $O(qP(x+1))$ bits. Assume $n>100qP$.
Lemma~\ref{lem:lowdim} settles $j=2$ and also $j=3$ when every plane meets $S$ in fewer than
$0.02n$ points.

Suppose $j=3$ and $|S\cap\Pi|\ge0.02n$ for some plane $\Pi$. The mean fraction of
$S\cap\Pi$ covered by a member of $T$ is at most $50\tau/q$. Thus at least half of $T$
cut $\Pi$ in lines meeting at most a $100\tau/q$ fraction of $S\cap\Pi$.
By~\eqref{eq:variance} there are at most $4q^3/|S\cap\Pi|\le200q^3/n$ such lines.
Those with fewer than $L=\lceil qe^{-b}/800\rceil$ lifts in $T$ account for at most
$(200q^3/n)(L-1)\le |T|/4$ planes. At least $|T|/(4q)$ lines remain, as each has $q$ lifts.
Use these remaining lines as the new support opposite $S\cap\Pi$.
Send $\Pi,L$ and use $U\cap\Pi$ and the lines with at least $L$ lifts in $V$ as domains.
The new support product is at least $n|T|/(200q)$ and the second domain has size at most
$|V|/L$. Thus the two logarithmic gaps are at most $x+\log 50$ and $y+\log(4q/L)$,
respectively, with $\log(4q/L)=O(K)$. The induction hypothesis in dimension two
gives $W$ with
$|W|=O(q^4/|T|)\le ne^{O(K)}$ and $|W\cap S|\ge0.99|S\cap\Pi|\ge n/100$.

For $j\ge4$ we adapt the projection argument of~\cite{O6}. Starting with $A_0=U$, we
perform three projections, each time projecting the original supports and restricting
the lift to the current set.
At step $r$ put $A=A_{r-1}$. Project $S,U$ from a uniform point $z$, omitting $z$,
and cut $T,V$ by $z^\perp$. By~\eqref{eq:variance}, the cut of $T$ has mean $\pi_j|T|$
and variance at most $|T|/q$. An incidence survives with probability at most $1/q$.
In any dimension $j\ge2$, distinct points collide only when $z$ lies on their line, an
event of probability $O(q^{1-j})$.
For $j\ge4$ we have $n^2q^{1-j}=o(n)$ since $n\le2q^{(j+1)/2}$. Thus Chebyshev's and Markov's inequalities give a centre with
$o(n)$ collisions in $S\times S$, at most $Cn|A|q^{1-j}$ in $S\times A$,
cut sizes $\Theta(|T|/q)$ and $O(|V|/q)$, and projected incidence density $O(\tau/q)$.
Indeed, the expected number of surviving incidences is at most $e(S,T)/q$, while the
projected supports have sizes $(1-o(1))n$ and $\Theta(|T|/q)$. The collision counts
above count ordered pairs of distinct points.

Send $z$ before using fresh tables in the quotient. The projected support product is
$\Theta(n|T|/q)$, so $b$ increases by at most $O(1)$. The bounds on the projected
domain sizes give the same conclusion for $x+y$.
By induction we obtain a set of at most $m_0=C_{\rm pr}q^{j+1}/|T|$ points
covering at least $0.99$ of the projected support.
Take its preimage in $A\setminus\{z\}$ as $A_r$, discarding fibres with more than
$C'(1+|A|q^{1-j})$ points of $A$, where $C'\ge\max\{1,100C\}$.
Each discarded $S$-point in such a fibre accounts for at least $C'|A|q^{1-j}$ collisions,
so these fibres cost at most $0.01n$ points. Each step loses at most $0.02n+o(n)$ points of $S$.
Since $|A_1|\le qm_0$ and $|A_{r+1}|\le C'm_0(1+|A_r|q^{1-j})$ for $r=1,2$,
$W=A_3$ retains at least $(0.94-o(1))n$ points and
\[
 |W|=O\bigl(m_0(1+m_0q^{1-j}+m_0^2q^{3-2j})\bigr)\le ne^{O(K)}.
\]
Indeed $m_0=O(ne^b)$, $m_0q^{1-j}=O(q^{(3-j)/2}e^{b/2})$ and
$m_0^2q^{3-2j}=O(q^{4-j}e^b)$ since $|T|^2\ge n|T|$.

Each centre costs $O_d(\sigma)$ bits. The calls in dimension $j-1$ use fresh tables
after the centre is fixed. There are at most three such calls per node and at most $d-2$
levels of recursion. The increase in $x+y$ along any branch is $O_d(K)$, so the total cost,
including the two final tests, is $O(qP(x+y+P))$ bits. The sum of the conditional failure
bounds is $O(e^{-cq})$. Applying the one-sided reduction in the original space gives
both retention bounds and the pointwise estimates of Lemma~\ref{in:A}.
\end{proof}

\subsection{Ordered sparse pairs}\label{sec:intervals}

To prove Lemma~\ref{in:B}, we use Lemma~\ref{in:A} to split the interval of labels.
On each separated interval, the cost of describing the covers for all the pairs
involves the width of the interval only once.

For $2\le j\le d$, let $\mathcal I=[b,b+G]\subseteq[\sigma,j\sigma]$. Fix a sufficiently
large constant $C_{\rm sep}\ge20$. We call $\mathcal I$ \emph{separated} if
\[
 \dist(\mathcal I,(\sigma/2)\mathbb Z)\ge C_{\rm sep}(G+P).
\]
The constants implicit in $O_d$ may depend on the fixed constant $C_*$ in the hypotheses.

We use the following local estimate for separated intervals. In Appendix~\ref{ap:ordered}
we prove it using a hyperbolic cosine weight in the plane and a common projection
in higher dimensions.

\begin{lemma}
\leavevmode\label{lem:separated}\pdfbookmark[3]{Lemma \ref{lem:separated}. Separated intervals}{local-interval}%
Let $\mathcal I$ be separated with $G>P$. Suppose $m$ pairs $S_i\subseteq U$, $T_i\subseteq V$
satisfy the hypotheses of Lemma~\ref{in:B} with $d$ replaced by $j$, $p=m$ and
$C_*=L$, where $L\ge1$ is fixed. Suppose that all $b_i$ lie in $\mathcal I$ and that
\[
 \log|U|\le(j+1)\sigma-b+LK,\qquad \log|V|\le b+G+LK.
\]
Then $O_d(qP(G+mP))$ bits suffice to specify sets $U_i\subseteq U$, $V_i\subseteq V$ for all
$i\in[m]$ such that, except with probability $O_d(\sigma^{-90})$, simultaneously
\[
\begin{aligned}
 |U_i|&\le Cq^{j+1}/|T_i|,& |U_i\cap S_i|&\ge0.8|S_i|,\\
 |V_i|&\le Cq^{j+1}/|S_i|,& |V_i\cap T_i|&\ge0.8|T_i|.
\end{aligned}
\]
We say that the procedure succeeds if all these bounds hold. For each $i$ and each fixed
$(x,y)\in U\times V$ satisfying the two target conditions at $i$ in Lemma~\ref{in:B} with
$C_*=L$, the probability of success with $(x,y)\notin U_i\times V_i$ is
$O_d(\sigma^{-95})$. The constants may also depend on $L$.
\end{lemma}

\begin{proof}[Proof of Lemma~\ref{in:B}]
\leavevmode\pdfbookmark[3]{Proof of Lemma \ref{in:B}}{proof-ordered}%
We adapt the \dn{ordered}{interval decomposition} in~\cite{D}, starting with the full
domains in dimension $d$ and the interval $[\sigma,d\sigma]$.
Replace each $b_i$ by $\max\{\sigma,\lfloor b_i\rfloor\}$, preserving order and changing
the logarithmic size estimates by at most one. At an interval $\mathcal I=[b,b+G]$
we maintain known domains $U,V$ with
\[
 \log|U|\le(d+1)\sigma-b+O(K),\qquad \log|V|\le b+G+O(K).
\]
If $G\le P$, take all flags in $U\times V$ and stop on this interval. There are at most
$q^de^{O(P)}$ by~\eqref{eq:variance}, since $|U||V|\le q^{d+1}e^{G+O(K)}$.

For $G>P$ put $S_i'=S_i\cap U$ and $T_i'=T_i\cap V$ for each index in the interval.
After each split, check only the supports $S_i,T_i$ whose index $i$ is assigned to the child under consideration.
For each such support $A$, the restriction from the parent to that child must remove at most $|A|/\sigma$ elements,
where $|A|$ denotes the original size of $A$.
Return $\mathcal D=\varnothing$ if a check or encoding fails or a size or retention bound is violated.
Over $O_d(\log\sigma)$ levels each support thus retains at least $90\%$ of its original size.
For each fixed point or hyperplane, the fraction of the opposite support incident with it
is therefore at most $10/9$ times the original fraction.
If $\mathcal I$ is separated, apply
Lemma~\ref{lem:separated} to these intersections in their original order with a sufficiently
large fixed $L$. Stop on this interval and take all flags in $U_i\times V_i$ for each pair.
Since $|U_i||V_i|=O_d(q^{2d+2}/(|S_i'||T_i'|))\le q^{d+1}e^{O(K)}$,
there are at most $q^de^{O(K)}$ such flags by~\eqref{eq:variance}.

If $G>P$ and $\mathcal I$ is not separated, bisect it, assigning ties to the lower half
and skipping empty children. The bound for equal indices and
$|S_i'||T_i'|\ge0.9^2q^{d+1}e^{-2C_*K}\ge q^{d+1}e^{-3C_*K}$ allow us to apply
Lemma~\ref{in:A} in the parent domains with $3C_*$ in place of $C_*$ throughout. For the lower half, apply Lemma~\ref{in:A}
to the pair with the smallest index $r$ in that half and replace only $V$ by the
resulting $V'$. Then $\log|V'|\le b_r+O(K)\le b+G/2+O(K)$. For the upper half,
use its largest index $r$ and replace only $U$ by $U'$. Here
$\log|U'|\le(d+1)\sigma-b_r+O(K)\le(d+1)\sigma-b-G/2+O(K)$.
Each bound uses the original support size up to a factor of $10/9$, so its constant
is independent of the depth. Thus one fixed $L\ge10C_*/9$ suffices for all applications
of Lemma~\ref{lem:separated}. Each split costs $O_d(qPG)$ bits, since the sum
of the two logarithmic gaps is at most $G+O(K)$ and $G>P$.

Let $\mathcal D$ be the union of the sets of flags from all terminal intervals.
At each width $G>P$ only $O_d(1)$ intervals split, since they have disjoint interiors
and lie within $O_d(G)$ of $(\sigma/2)\mathbb Z$. Their widths sum to $O_d(\sigma)$ over
all levels. The terminal intervals have total width at most $(d-1)\sigma$ and contain
$p$ pairs in all, so $|\mathcal D|\le pq^de^{O(P)}=q^de^{O(P)}$ as $\log p=o(P)$.
Writing $m$ for the number of pairs in each terminal interval, we obtain from
Lemma~\ref{lem:separated} and the cost of each split a total of
\[
 O_d\left(qP\sum_{\rm splits}G+qP\sum_{\rm terminal\ intervals}(G+mP)\right)
 =O_d\bigl(qP(\sigma+pP)\bigr)\ \mbox{bits}.
\]
This bound absorbs the $\sigma^{O_d(1)}$ bits needed for the tree, labels, sizes and
decoding parameters. These records determine $\mathcal D$.

Fix an index $i$ and an eligible flag $(x,y)$ before drawing the tables.
If $i$ lies in the lower half of a split, then $r\le i$. Thus $y$ and every surviving
member of $T_i$ meet at most a $10C_*/(9q\lambda)$ fraction of $S_r'$.
If $i$ lies in the upper half, then $r\ge i$, so $x$ and every surviving member of
$S_i$ satisfy the same bound against $T_r'$. In either case the other side is unchanged.

Condition on the history just before the call to Lemma~\ref{in:A} for a given child.
For each index assigned to this child, the probability that the restriction removes a fixed
surviving element of either support is at most $\sigma^{-100}$, since the call uses a fresh table.
The same bound holds for each surviving endpoint of the target if $i$ is assigned to this child.
Thus for each support $A$ checked at this child, the expected number of elements lost in this step
is at most $|A|\sigma^{-100}$. By Markov's inequality, each check fails with probability at most $\sigma^{-99}$.
With at most $2p$ checks and $O_d(1)$ calls per level, the total failure probability at splits
is $O_d((p\sigma^{-99}+e^{-cq})\log\sigma)$. Along the single branch of $i$, the probability of losing either
target endpoint in a restriction is $O_d(\sigma^{-100}\log\sigma)$.

The terminal calls to Lemma~\ref{lem:separated} fail with total probability $O_d(p\sigma^{-90})$.
If both endpoints reach the terminal interval of $i$, they are included for $G\le P$.
For $G>P$ they still satisfy the target conditions with $L\ge10C_*/9$, so the conditional
probability of success with a miss is $O_d(\sigma^{-95})$. Thus, as $p\le\sigma^2$,
\[
 \Prob(\text{target missed})\le C\bigl(\sigma^{-96}+p\sigma^{-90}+\sigma^{-95}\bigr)
 =O_d(\sigma^{-88}).\qedhere
\]
\end{proof}

\par\medskip
\noindent\textbf{Declaration of AI use.} The authors used AI to help check proofs and
finite-field computations, search the literature and revise the exposition.
The authors take full responsibility for the content.

\pdfbookmark[1]{References}{bibliography}

\appendix

\section{Proof of Lemma~\ref{lem:lowdim}}\label{ap:geometry}

We use the notation and assumptions of Section~\ref{sec:induction}. Adapting the moment
argument of~\cite{O6} and the \dn{sparse-pairs}{sampling argument} of~\cite{D}, we construct
the one-sided cover required by Lemma~\ref{lem:lowdim}.

In dimension three, two distinct planes through a point meet in a line. To control their
overlap on $S$, we first bound the number of lines containing many points. We combine the
tangent-plane argument of~\cite{O6}, based on~\cite{EKS,GK}, with pruning~\cite{KSS,Qu}
to allow coplanar triples of lines.

\begin{lemma}\label{lem:richlines}
\leavevmode\pdfbookmark[2]{Lemma \ref{lem:richlines}. Rich lines}{rich-lines}%
Let $\mathcal S$ consist of at most $n$ points of $\PG(3,q)$ with $q$ prime.
If $m_{\rm r}>0$, $m_{\rm r}^3/n\to\infty$ and $\max_\Pi|\mathcal S\cap\Pi|=o(m_{\rm r}^2)$ over all planes,
then for large $q$ at most $4n/m_{\rm r}$ lines contain at least $m_{\rm r}$ points of $\mathcal S$.
\end{lemma}
\begin{proof}
Among these lines repeatedly delete any with fewer than $m_{\rm r}/2$ points of $\mathcal S$
on at least three current lines. Each deletion charges at least $m_{\rm r}/2$ points of degree
at most two, each charged at most twice. Hence at most $4n/m_{\rm r}$ lines are deleted.

If any remain, take a nonzero homogeneous polynomial $f$ of least degree $D_f$ vanishing
identically on them. Interpolating on $\mathcal S$ gives $D_f=O(n^{1/3})=o(m_{\rm r})$,
since there are $\binom{a+3}3$ monomials of degree $a$ and more than $a$ zeros on a
line force identical vanishing. As $D_f<q=\operatorname{char}\F_q$ by $m_{\rm r}\le q+1$,
some partial derivative is nonzero and by minimality does not vanish identically
on some remaining line. Take this line to be $x=y=0$ in coordinates $(x,y,z,w)$.
Then $f(x,y,z,1)$ has linear part in $x,y$ equal to $xA(z)+yB(z)$, with $A,B$
of degrees below $D_f$, not both zero.

Omitting infinity and common zeros of $A,B$ leaves at least $m_{\rm r}/2-D_f$ points with
two other lines. Their directions are $(B(z),-A(z),c)$ for distinct $c$ by the
linear term. The coefficient of $u^2$ in $f(uB(z),-uA(z),z+cu,1)$ is
$c(BA'-AB')(z)$ plus a term independent of $c$. It vanishes for both values, so
$BA'-AB'\equiv0$ since $m_{\rm r}/2-D_f>2D_f$. Hence $(A:B)$ is constant. Indeed, if both
are nonzero, the reduced ratio $a/b$ satisfies $a\mid a'$ and $b\mid b'$, forcing
both constant since their degrees are below $q$. Writing $(A:B)=(\alpha:\beta)$, all
these lines lie in $\alpha x+\beta y=0$. Choosing one at each of $k=\lfloor m_{\rm r}/4\rfloor$ points gives
$k$ distinct lines, hence at least $km_{\rm r}-\binom k2$ points of $\mathcal S$ in that plane,
a contradiction.
\end{proof}

\begin{proof}[Proof of Lemma~\ref{lem:lowdim}]
For each point $z$ we use the hyperplanes through $z$ missed by a random sample to
decide whether to include $z$ in $W$. To control the dependence among the corresponding
indicators, we first bound the overlaps of these hyperplanes on the support.

\smallskip\noindent\textit{Geometric estimates.}
For $j=3$ list planes $\Pi_i$ by successively removing
a largest remaining plane section $C_i$ until all sections have size $<n/\sqrt q$.
Send the ordered planes and sizes in $O(\sqrt q\log q)$ bits.
There are $s_0\le\sqrt q$ sections, each of size at most $0.02n$. For $j=2$ the list is empty.
For each centre $z$ set aside the first section $O_z=C_i$
with $z\in\Pi_i$, or $\varnothing$ if none, and put $X_z=S\setminus(O_z\cup\{z\})$,
$f_z=|O_z|/n$ and $B_*=q^j/n$.

For each hyperplane $H$ put $\lambda_H=q|H\cap S|/n$ and define
\[
 D_H=(\lambda_H-1)^2+\sum_i\big((q|H\cap C_i|-|C_i|)/n\big)^2,
 \qquad \mathcal E=\{H:D_H>10^{-4}\}.
\]
By \eqref{eq:variance} and $q\pi_j=1+O(q^{-j})$ each $E\in\{S,C_1,\ldots,C_{s_0}\}$ contributes
$O(q^{j+1}|E|/n^2)$, so $\sum_HD_H+\sum_{H\in\mathcal E}(1+\lambda_H)=O(qB_*)$.
The incident sum of weights $\min(1,D_H)$ has mean $O(B_*)$ and total squared
deviation $O(q^jB_*)$ by duality. The number of centres where the sum exceeds $B_*e^{P/20}$ is $O(q^jB_*/(B_*e^{P/20})^2)=O(ne^{-P/10})=o(n)$.
Fix $z$. Call $H$ typical if $z\in H$ and $H\notin\mathcal E$. Suppressing $z$, put
$v_H=q|H\cap X_z|/n$ and $\delta_H=v_H-1+f_z$.
For typical $H$ we have $|\delta_H|\le2\sqrt{D_H}+q/n$ and hence $0.95\le v_H\le2$,
since $f_z\le0.02$. Outside the exceptional centres,
\begin{equation}\label{eq:centre}
 |\{H\in\mathcal E:z\in H\}|+\sum_{H\ {\rm typical}}\delta_H^2
 =O\bigl(B_*e^{P/20}+B_*q/n\bigr)=O(B_*e^{P/20}).
\end{equation}

Choose the even moment order $p_*=2\lceil16(\log q)/P\rceil$ and put $t_*=(100p_*)^{-1}$.
For distinct typical hyperplanes $H,H'$ put $\theta_{HH'}=q|H\cap H'\cap X_z|/n$.
Off $o(n)$ centres we have
\begin{equation}\label{eq:geom-ov}
 \sum_{H\ne H'}\theta_{HH'}^6\le B_*^2e^{P/20},\qquad
 \max_H\sum_{H'\ne H}\theta_{HH'}^6=O(B_*).
\end{equation}
Off $ne^{O(P)}$ centres each typical $H$ also has at most $B_*e^{-3P}$ strong partners
$H'$ with $\theta_{HH'}>t_*$. For $j=2$ all overlaps vanish.

For $j=3$ write $a_\ell=q|\ell\cap X_z|/n$ on lines through $z$, so $\theta_{HH'}=a_{H\cap H'}$.
These weights sum to at most $q$ overall and to $v_H\le2$ in $H$. Each line gives
at most $q$ partners per $H$, proving the row bound since $q\le2B_*$.
Put $a_0^2=Pq^{3/2}/n$ and $W_z=\sum_{\ell:\,a_0<a_\ell\le2}a_\ell^2$.
On contributing lines $a_\ell\le2$, so $a_\ell^6\le2a_0^4a_\ell$ below the cutoff.
Splitting at $a_0$ and using $\ind_{\{a_\ell>t_*\}}\le(a_\ell/t_*)^3$ gives
\[
 \sum_{H\ne H'}\theta_{HH'}^6=O(q^3a_0^4+q^2W_z),\qquad
 |\{H':\theta_{HH'}>t_*\}|=O\bigl(qt_*^{-3}(a_0^2+W_z)\bigr).
\]
Here $q^3a_0^4=B_*^2P^2=o(B_*^2e^{P/20})$ and $qt_*^{-3}a_0^2/(B_*e^{-3P})=Pt_*^{-3}q^{-1/2}e^{3P}=o(1)$.
Thus if $\sum_zW_z=O(q^2)$, Markov gives respectively
$O(q^4e^{-P/20}/B_*^2)=O(ne^{-P/20})=o(n)$ and $O(q^3e^{3P}/(B_*t_*^3))=ne^{O(P)}$ exceptions,
since $n\le2q^2$ and $\log p_*=o(P)$.

To prove $\sum_z W_z=O(q^2)$ we may assume $a_0\le2$. For $a_0\le u\le2$, $m_{\rm r}=nu/(2q)$ satisfies
$m_{\rm r}\ge P\sqrt q/4$ and $m_{\rm r}^2\sqrt q/n\ge P/4$, hence $m_{\rm r}^3/n\to\infty$.
A line with $a_\ell>u$ lying in no listed plane retains at least $m_{\rm r}$ points in the common remainder,
since it loses at most $s_0$ points. The remaining plane sections have size
$<n/\sqrt q$, so Lemma~\ref{lem:richlines} gives $O(n/m_{\rm r})$ such lines and
$O(q^2/u)$ pairs $(z,\ell)$. The dyadic ranges $u<a_\ell\le2u$ contribute $O(q^2u)$ each, hence $O(q^2)$ in total.

For the remaining lines counted in $W_z$ let $\Pi_i$ be the first plane containing $\ell$. All but at most $s_0$
points of $S$ on $\ell$ lie in $C_i$, so $|\ell\cap C_i|\ge|\ell\cap X_z|/2$.
An earlier plane must contain $z$, as otherwise $O_z=C_i$ leaves at most $s_0$ points.
There are at most $i-1$ such centres on $\ell$. For fixed $i$, sum over the distinct
contributing lines assigned to $\Pi_i$. Each contains at least two points of $C_i$,
and each pair of points determines a unique line. Thus
\[
 \sum_\ell|\ell\cap C_i|^2
 \le 4\sum_\ell\binom{|\ell\cap C_i|}{2}
 \le 4\binom{|C_i|}{2}.
\]
Their total contribution over all $i$ is $O((q/n)^2\sum_i i|C_i|^2)=O(q^2)$
since $i|C_i|\le n$ and $\sum_i|C_i|\le n$.

\smallskip\noindent\textit{Sampling.}
We seek a family of missed hyperplanes that has few incidences with $S$ but many
incidences with most points of the ambient space.
Draw six independent batches of $\mathrm{Pois}(q\eta)$ uniform samples from $S$
with replacement, where $\eta=P/6$. Let $N_r$ be the counting measure of batch $r$,
$\mathcal Z$ be the hyperplanes of $\mathcal E$ missed by all batches and
$Z_z$ their number through $z$. Put $\zeta=e^{-b-2P\tau}$. Since $P=K\lambda$,
$\log(1/\zeta)=b+2P\tau=O(K)=o(P)$. Fix $c_*=1/16$. With probability $\Omega(\zeta)$,
\begin{equation}\label{eq:signal}
 |\mathcal Z|\ge c_*qB_*\zeta,\qquad
 \sum_{H\in\mathcal Z}\lambda_H\le0.001|\mathcal Z|.
\end{equation}
Indeed, $H$ is missed with probability $e^{-P\lambda_H}$, and at least half of $T$
have $\lambda_H\le2\tau\le1/2000$ for large $q$, hence lie in $\mathcal E$. Only $\lambda_H>1/1000$ can give
negative terms in
$Y=\sum_{H\in\mathcal Z}(1-1000\lambda_H)$, so
\[
 \E Y\ge |T|e^{-2P\tau}/4-1000e^{-P/1000}\sum_{H\in\mathcal E}\lambda_H
 \ge 2c_*qB_*\zeta .
\]
Here $|T|e^{-2P\tau}\ge qB_*\zeta$ and the subtracted term is $O(qB_*e^{-P/1000})=o(qB_*\zeta)$.
Since $Y\le|\mathcal E|=O(qB_*)$, we have
$c_*qB_*\zeta\le\E Y-c_*qB_*\zeta\le|\mathcal E|\Prob(Y\ge c_*qB_*\zeta)$.
This event implies both bounds in~\eqref{eq:signal}.

On \eqref{eq:signal}, $\sum_{z\in S}Z_z\le0.001n|\mathcal Z|/q$ by double counting.
Thus $Z_z\le0.1|\mathcal Z|/q$ on at least $0.99n$ points of $S$, whereas
\eqref{eq:variance} gives $Z_z\ge0.8|\mathcal Z|/q$ outside
$O(q^{j+1}/|\mathcal Z|)=O(n/\zeta)=ne^{O(K)}$ points.
To estimate $Z_z$ from the samples, we subtract the same reference value $\beta_z$
from the six indicators on $X_z$. For a typical $H$ the probability of missing
$H\cap X_z$ in one batch is $e^{-\eta v_H}$, which we compare with $\beta_z$ below.
Let $W$ consist of all sampled points and the unsampled $z\in U$ satisfying
\[
 \sum_{H\ni z}\prod_{r=1}^6\left[
 \ind_{\{N_r(H\cap O_z)=0\}}
 \big(\ind_{\{N_r(H\cap X_z)=0\}}-\beta_z\big)\right]<|\mathcal Z|/(2q),
 \qquad\beta_z=e^{-\eta(1-f_z)}.
\]
For each sample the first listed plane containing it, if any, identifies its section. Hence the list with sizes, the batches,
$n$ and the integer $|\mathcal Z|$ suffice, without the identities of the missed hyperplanes.
At an unsampled $z$ satisfying~\eqref{eq:centre}, the contribution of $\mathcal E$ is
$(1-\beta_z)^6 Z_z+O(B_*e^{P/20}\beta_z)$, since a hit costs at most $\beta_z$.
The error is $o(B_*\zeta)$ as $f_z\le0.02$.

\smallskip\noindent\textit{The moment bound.}
It remains to bound the contribution $T_z$ of the typical hyperplanes. We use the second
moment to retain most points of $S$ and a higher moment to control the size of $W$.
Write $\E_z$ for expectation conditional only on $z$ being unsampled and the restrictions
of the counting measures $N_r$ to $O_z\setminus\{z\}$. This fixes the first indicators. We condition on neither
\eqref{eq:signal} nor the total sample size.
By Poisson splitting the counts $N_r(\ell\cap X_z)$ on lines through $z$ are independent
with means $\eta a_\ell$, where $a_\ell=q|\ell\cap X_z|/n$ in either dimension.
Under \eqref{eq:centre} and \eqref{eq:geom-ov}, requiring the strong partner bound
only for $s=p_*$, we claim that for $s\in\{2,p_*\}$, uniformly under this conditioning,
\begin{equation}\label{eq:mom-high}
 B_*^{-s}\E_z|T_z|^s\le e^{-0.4sP}.
\end{equation}
Put $Y_{r,H}=\ind_{\{N_r(H\cap X_z)=0\}}-\beta_z$. Since $s$ is even and the six batches
on $X_z$ remain independent and identically distributed, expansion gives
\[
 \E_z|T_z|^s\le\sum_{H_1,\ldots,H_s}
   \left|\E_z\!\left[\prod_{i=1}^sY_{1,H_i}\right]\right|^6 ,
\]
where the sum runs over ordered tuples of typical hyperplanes through $z$. In particular, we take
the signed expectation for one batch before taking the absolute value.

In each tuple join positions with equal hyperplanes or strong partners.
Let $\nu$ count the components. In one batch expose the counts on positive-weight lines
shared by different components. These occur only for $j=3$. Those in $H$ form a set
$I_H$ of at most $s-1$ lines of total weight $w_H\le p_*t_*=0.01$.
The components are now conditionally independent. For a nonsingleton the mean
absolute product is at most $e^{-0.9\eta}+\beta_z$ by keeping one factor, since
$v_H-w_H\ge0.95-0.01>0.9$. For a singleton the signed mean has modulus at most
\[
 C\eta e^{-0.9\eta}\left(|\delta_H|+\sum_{\ell\in I_H}
 \max\{a_\ell,\ind_{\{\ell\text{ hit}\}}\}\right).
\]
Indeed, an exposed hit costs at most $\beta_z$. Otherwise apply the mean value
theorem to $e^{-\eta(v_H-w_H)}-\beta_z$.

Choose for each singleton either $|\delta_H|$ or a line in $I_H$. Let $w$ be the
maximum product of the chosen deviations and line weights, counting each line once.
A line chosen $k\ge1$ times contributes at most
$a_\ell^k+1-e^{-\eta a_\ell}\le(1+\eta)a_\ell$ on averaging, since the $k$ factors
share one count and $a_\ell\le t_*$. Expanding over at most $s^s$ choices bounds
the one-batch contribution by $e^{-0.9\nu\eta}(Cs\eta^2)^s w$.
For the six batches the bound is $e^{-0.9\nu P}(Cs\eta^2)^{6s}w^6$.
Since $p_*\eta=\Theta(\sigma)$, the logarithm of the middle factor is $O(s\log(2p_*\eta))=o(sP)$.

For each tuple fix a choice attaining $w$. We sum $w^6$ with weight $1/B_*$ per entry,
using $B_*\ge q^{(j-1)/2}/2$ since $n\le2q^{(j+1)/2}$.
Start each nonsingleton with a strong pair at cost $t_*^{-6}e^{P/20}$
by \eqref{eq:geom-ov}, or a repetition at cost $O(q^{j-1}/B_*^2)=O(1)$ if all equal.
Extend along a spanning tree at cost $B_*^{-1}+e^{-3P}\le e^{-P}$ per~entry by the partner bound, with no extensions for $s=2$.
Record each singleton choosing a deviation at cost $O(e^{P/20})$ by
\eqref{eq:centre} and $|\delta_H|<1$.

Line choices occur only for $j=3$, where $B_*\ge q/2$.
At this stage every unrecorded position is a singleton for which a line was chosen.
For each singleton choosing a line, fix a witness position in another component whose hyperplane contains that line.
Take an unrecorded singleton $H$ with witness $H'$. The pair determines $\ell=H\cap H'$.
With weight $a_\ell^6$, summing over $H$ for fixed $H'$ costs $O(1)$ by the row bound in~\eqref{eq:geom-ov}.
If $H'$ is unrecorded, sum over both at cost at most $e^{P/20}$ by the total bound.
In the same step record every remaining position whose hyperplane contains $\ell$, at cost
$(q+1)/B_*=O(1)$ each. No unrecorded plane contains $\ell$, so $a_\ell^6$ is charged only once.
Omitting the uncharged factors in $w^6$, all at most one, gives an upper bound.

For each position record its component, role, step and, when needed, its parent or witness.
A singleton's role specifies whether it uses a deviation or a line. In the latter case its plane
and the witness plane determine the line. This gives $s^{O(s)}$ patterns. For each pattern
sum in reverse order of recording, dropping unused restrictions since the bounds are uniform
in earlier entries.
The patterns, $(Cs\eta^2)^{6s}$, powers of $t_*^{-1}$ and constants per entry cost
$e^{O(s\log(2p_*\eta))}=e^{o(sP)}$ in total. Each component of size $m$ incurs at most
one factor $e^{P/20}$ and thus contributes at most
\[
 e^{-0.9P+P/20-\max\{m-2,0\}P}\le e^{-0.425mP}.
\]
Multiplying over components gives $e^{-0.425sP+o(sP)}\le e^{-0.4sP}$
for both moment orders, proving~\eqref{eq:mom-high}.

\smallskip\noindent\textit{Size, coverage and description length.}
Apply Markov's inequality under the conditioning in \eqref{eq:mom-high}.
Since $\log(1/\zeta)=o(P)$, averaging gives
$\Prob(z\text{ unsampled},\ |T_z|>c_*B_*\zeta/10)\le(10/(c_*\zeta))^s e^{-0.4sP}\le e^{-sP/4}$
at each eligible centre. For coverage ($s=2$), we exclude only the $o(n)$ points of $S$
exceptional in \eqref{eq:centre} or \eqref{eq:geom-ov}.

By Markov's inequality, the probability of more than $0.01n$ errors on the
remaining points of $S$ is $O(e^{-P/2})$.
For the size bound ($s=p_*$) we also exclude the $ne^{O(P)}$ exceptions to the strong
partner bound. A union bound over $O(q^3)$ centres gives $O(q^{-5})$ since $p_*P\ge32\log q$. Both bounds and the Poisson tail above
$2qP$ samples are $o(\zeta)$. Thus~\eqref{eq:signal} holds without these failures
with probability $\Omega(\zeta)$. At unsampled centres outside the respective errors and exceptions the
test sum is $(1-\beta_z)^6Z_z\pm(0.1+o(1))|\mathcal Z|/q$. The second moment
therefore gives coverage of at least $(0.98-o(1))n$ points of $S$ and the higher
moment bounds the size by $ne^{O(P)}$, including exceptions and samples.

Each public proposal uses six independent $\mathrm{Pois}(q\eta)$ lengths and independent uniform draws from $U$.
We require all draws to lie in $S$ and the joint event above to hold. For $m\le2qP$ draws
the likelihood ratio is $(n/|U|)^m\ge e^{-2qPx}$, so success has probability
$\Omega(\zeta e^{-2qPx})$. Thus $O(qP(x+1))$ bits suffice for failure probability $O(e^{-cq})$,
including $O(\sqrt q\log q)$ bits for the ordered planes and their sizes and $O(\sigma)$ for
$n$, $|\mathcal Z|$ and the lengths. On failure return the empty set.
\end{proof}

\section{Proof of Lemma~\ref{lem:separated}}\label{ap:ordered}

We use the notation of Section~\ref{sec:intervals}. Following the \dn{ordered}{ordered-pair
argument} in~\cite{D}, we first show how to recover both sides from a partial cover of each
$S_i$. We then construct these covers in the plane and proceed by induction.

\begin{proof}[Proof of Lemma~\ref{lem:separated}]
We induct on $j$ for arbitrary fixed $L$. We keep $d,K,P$ fixed and establish the stronger
failure bound $O_d(me^{-cq})$. On failure we return empty sets.
Put $a=\lceil G+P\rceil$. By~\eqref{eq:scale},
$K+\log(m\lambda)=o(P)$. Reversing the order, exchanging sides and replacing
each label $b_i$ by $(j+1)\sigma-b_i$ preserves all hypotheses.
The reflected interval is $[(j+1)\sigma-b-G,(j+1)\sigma-b]$, so the two domain bounds
are interchanged and separation is preserved.
One bit specifies
the orientation. By separation we may therefore assume
\[
 (j+1)\sigma/2+10a\le b\le b+G\le j\sigma-10a.
\]

\smallskip\noindent\textit{The two-pass reduction.}
We recover both sides in two passes. Choosing the row lengths according to successive
label differences makes their sum telescope. Suppose we have sets $W_i\subseteq U$ with $|W_i|\le |S_i|e^{O(K)}$
and $|X_i|\ge |S_i|/2$, where $X_i=W_i\cap S_i$. Put $V_0=V$, $b_0=b+G$ and
$R_i=q^{j+1}/|S_i|$. Independently for each $i$ take a row of
$\ell_i=\lceil20(2L+110)q(b_{i-1}-b_i+K)\rceil$ uniform draws from $X_i$.
In increasing order of $i$, keep in $V_i$ those points of $V_{i-1}$ hit fewer than
$\ell_i/(5q)$ times by row $i$.

By the \hyperlink{one-sided-reduction}{first test} in Section~\ref{sec:induction},
at most $16q^{j+1}/|X_i|\le32R_i$ points have
hit rate below $1/(2q)$. Provided all preceding bounds $|V_h|\le64R_h$ hold,
$|V_{i-1}|/R_i\le64e^{b_{i-1}-b_i+2LK}$, also for $i=1$. The conditional expected
number of other points admitted is at most
\[
 |V_{i-1}|e^{-\ell_i/(20q)}\le64e^{-110K}R_i\le\sigma^{-100}R_i.
\]
Thus by Markov's inequality the probability of any size violation is at most
$m\sigma^{-100}$. Each point of $T_i$ and each eligible second endpoint at $i$
has hit rate at most $2L/(q\lambda)\le1/(20q)$ in every row $h\le i$.
The rejection bound from the same test gives miss probability at most
$m\sigma^{-100}$. By Markov's inequality and a union bound, all size bounds and
$|V_i\cap T_i|\ge0.9|T_i|$ hold jointly with probability at least
$1-(m+10m^2)\sigma^{-100}\ge0.9$.

Use one public table per pass. Accept a uniform proposal from $\prod_i W_i^{\ell_i}$
if it lies in $\prod_i X_i^{\ell_i}$ and meets all size and retention bounds.
Its success probability is at least
\mbox{$0.9\prod_i(|X_i|/|W_i|)^{\ell_i}\ge \exp(-O(K\sum_i\ell_i))$}.
Since $\sum_i\ell_i=O(q(G+mK))$ by telescoping, $O(qK(G+mK))$ index bits
give failure probability at most $e^{-q}$.

For the reverse pass apply the same argument in reverse order with sides exchanged
and labels reflected, starting from all of $U$. The sets $V_i$ serve as the new $W_i$,
since $|V_i|\le64R_i\le |T_i|e^{O(K)}$ and $|V_i\cap T_i|\ge0.9|T_i|$.
This gives $|U_i|\le64q^{j+1}/|T_i|$ and $|U_i\cap S_i|\ge0.9|S_i|$ at the same cost.
In each pass, the accepted rows are uniform on the support product conditioned on
the joint bounds. This increases the miss probability by at most a factor of $1/0.9$.
The reverse bound holds for every successful first pass since the table is fresh.
For each fixed eligible target $(x,y)$ at $i$, the probability that both passes succeed
and $(x,y)\notin U_i\times V_i$ is at most $2m\sigma^{-100}/0.9=O(\sigma^{-98})$.
In addition to the two indices, we send the integer row lengths in $O(m\sigma)$ bits.
Thus it remains to construct the $W_i$. We first do so in the plane using a hyperbolic
cosine weight and then reduce higher dimensions to this case.

\smallskip\noindent\textit{The planar case.}
For $j=2$ fix $S=S_i$, $T=T_i$. Since $K=o(a)$, the interval bounds give
$qe^{8a}\le n=|S|\le q^{3/2}e^{-8a}$ and $|U|\le ne^{2a}$.
Motivated by the \dn{short-rows}{short rows} in~\cite{D} and Poisson smoothing
in~\cite{OSW}, we estimate a squared weight from one batch. Put $\rho=4P^2/a$ and
\begin{equation}\label{eq:plane-score}
 H(v)=\frac{\cosh(P\sqrt{1-v})-1}{\cosh P-1},\qquad
 F(v)=e^{-\rho v/2}H(v),\qquad f(s)=\frac{s!}{\rho^s}[v^s]H(v)^2 .
\end{equation}
Here $[v^s]$ extracts a Taylor coefficient. The series for $\cosh$ makes $H$ entire,
with $\cos(P\sqrt{v-1})$ replacing $\cosh(P\sqrt{1-v})$ for $v>1$.
For $v\ge0$ and $N_v\sim\mathrm{Pois}(\rho v)$ we have
\[
 \E f(N_v)=e^{-\rho v}\sum_{s\ge0}f(s)\frac{(\rho v)^s}{s!}
 =e^{-\rho v}H(v)^2=F(v)^2.
\]
Since $H(-v)$ has nonnegative coefficients, $f(0)=1$ and for $s\ge1$,
\[
 |f(s)|\le\frac{s!}{s^s}H(-s/\rho)^2
 \le Ce^{-s/2+\sqrt{sa}}\le Ce^{a/2}.
\]
Indeed $s!/s^s\le e\,2^{-s}$ by AM--GM and
$2P(\sqrt{1+s/\rho}-1)\le2P\sqrt{s/\rho}=\sqrt{sa}$.

For each line $\ell$ put $v_\ell=q|S\cap\ell|/n$ and $w_\ell=F(v_\ell)^2$.
Write $Z=\sum_\ell w_\ell$ and $Z_z=\sum_{\ell\ni z}w_\ell$.
For $0\le v\le1/2$, $\sqrt{1-v}\ge1-v$ and $\rho\le4P$ give
$H(v)\ge ce^{-Pv}$ and $F(v)^2\ge ce^{-6Pv}$. On $T$ we have $v_\ell=O(1/\lambda)$, so
$Z\ge |T|e^{-O(P/\lambda)}\ge(q^3/n)e^{-O(K)}$.
Differentiating~\eqref{eq:plane-score} and using $\sinh u\le u\cosh u$ and
$|\sin u|\le u$ for $u\ge0$, together with $\sqrt{1-v}\le1-v/2$ on $[0,1]$, gives, for all $v\ge0$,
\[
 |F(v)|+P^{-2}|F'(v)|\le Ce^{-P\min(v,1)/2}.
\]
As $F(1)=0$, the mean value theorem on $[1/2000,2]$ gives
$vF(v)^2\le CP^4e^{-P/2000}(v-1)^2\le Ce^{-P/4000}(v-1)^2$.
The last bound holds directly for $v\ge2$.
By~\eqref{eq:variance} and $q\pi_2=1+O(q^{-2})$ we have
\mbox{$\sum_\ell(v_\ell-1)^2=O(q^3/n)$}. Thus lines with $v_\ell\ge1/2000$ contribute
$O((q^3/n)e^{-P/4000})=o(Z)$ to $\sum_\ell v_\ell w_\ell$, since $K=o(P)$. Hence
$\sum_{z\in S}Z_z=(n/q)\sum_\ell v_\ell w_\ell\le(n/q)(1/2000+o(1))Z$, so $Z_z\le0.1Z/q$ on at least $0.99n$ points of $S$.
Conversely, $0\le w_\ell\le1$ for large $P$, so~\eqref{eq:variance} applied by duality
to $w_\ell/Z$ gives $Z_z\ge0.8Z/q$ outside at most $Cq^3/Z\le ne^{O(K)}$ points.

To locate the points with small $Z_z$ from a short sample, we use the estimator $f$ in
\eqref{eq:plane-score} on the punctured lines through $z$.
Let $N$ be the counting measure of $\mathrm{Pois}(q\rho)$ independent uniform draws from $S$.
Define
\[
 M_z=\sum_{\ell\ni z} f\bigl(N(\ell\setminus\{z\})\bigr),\qquad
 W_i=\{z\in U:M_z<\lfloor Z\rfloor/(2q)\}.
\]
The punctured lines through $z$ are disjoint. Poisson splitting gives
$\operatorname{Var}M_z\le(q+1)\sup_s|f(s)|^2=O(qe^a)$ and
$\E M_z=\sum_{\ell\ni z}F(q|(S\cap\ell)\setminus\{z\}|/n)^2$.
Each argument differs from $v_\ell$ by at most $q/n$. By the reverse triangle
inequality for the Euclidean norm and the derivative bound,
\[
 \frac{|\sqrt{\E M_z}-\sqrt{Z_z}|}{\sqrt{Z/q}}
 \le \frac{CP^2q^{3/2}/n}{\sqrt{Z/q}}
 \le P^2\sqrt{q/n}\,e^{O(K)}=o(1).
\]
Thus $\E M_z\le0.2Z/q$ when $Z_z\le0.1Z/q$, and $\E M_z\ge0.75Z/q$ when
$Z_z\ge0.8Z/q$. Count an error if a point in the first range is excluded from $W_i$
or one in the second range is admitted. Since $Z\to\infty$, either error requires
$|M_z-\E M_z|>Z/(5q)$. Chebyshev's inequality gives
\[
 \Prob\bigl(|M_z-\E M_z|>Z/(5q)\bigr)
 \le Cq^3e^a/Z^2\le(n^2/q^3)e^{a+O(K)}\le e^{-15a+O(K)}.
\]
The expected number of errors in $U$ is at most $ne^{-13a+O(K)}=o(n)$.
Since $a=O_d(\sigma)$ gives $q\rho\to\infty$, Markov's inequality and the Poisson
tail bound give at most $0.01n$ errors and at most $2q\rho$ draws with probability
at least $1/2$. Then $|W_i|\le ne^{O(K)}$ and $|W_i\cap S|\ge0.98n$.

Send $a,\lfloor Z\rfloor$ in $O(\sigma)$ bits. Each public proposal uses the same
Poisson law for the length and draws uniformly from $U$. The probability that all
draws lie in $S$ and the preceding event holds is at least
$\tfrac12(n/|U|)^{2q\rho}\ge\tfrac12 e^{-4aq\rho}=\tfrac12 e^{-16qP^2}$.
Thus $O(qP^2)$ bits per pair suffice with failure probability at most $e^{-q}$.
The decoder recovers $W_i$ from the row and the transmitted threshold.
Doing this for all $m$ pairs and applying the two passes proves the assertion for $j=2$.

\smallskip\noindent\textit{The induction step.}
For $j\ge3$ choose $z$ uniformly in $\PG(j,q)$ and project from $z$.
Let $U'$ consist of the images having a unique preimage in $U\setminus\{z\}$.
For $E'=E\cap z^\perp$,~\eqref{eq:variance} gives $\E|E'|=\pi_j|E|$ and
$\operatorname{Var}|E'|\le |E|/q$. Thus $|E|/(2q)\le|E'|\le2|E|/q$
simultaneously for $E=V,T_1,\ldots,T_m$ except with probability
$O((m+1)q/\min_i|T_i|)=o(1)$.

Discard $s\in S_i$ if $s=z$, its image is outside $U'$, or
$|s^\perp\cap T_h'|>2L|T_h|/(q^2\lambda)$ for some $h\ge i$.
For fixed $i,h,s$ the last count has mean and variance at most $L|T_h|/(q^2\lambda)$
by the cut bounds applied to $s^\perp\cap T_h$. By Chebyshev's inequality and the
collision estimate in Section~\ref{sec:induction}, the probability of a loss for this triple is
\[
 O(q^{1-j}|U|+q^2\lambda/|T_h|)
 =O\bigl((1+\lambda)q^{(3-j)/2}e^{-10a+O(K)}\bigr)=o(m^{-2}).
\]
Here $|U|\le q^{(j+1)/2}e^{-10a+LK}$ and $|T_h|\ge q^{(j+1)/2}e^{10a-LK}$.
Averaging over $s\in S_i$ and summing over all $i\le h$ bounds the expected sum
of the discarded fractions by $m^2o(m^{-2})=o(1)$. By Markov's inequality we can fix
a centre satisfying all cut bounds and losing $o(|S_i|)$ points from every $S_i$.

Sending $z$ in $O_d(\sigma)$ bits determines $U',V'$ in fixed quotient coordinates.
For $s\ne z$, incidence with a hyperplane through $z$ is preserved in the quotient.
Since $|U'|\le|U|$, $|S_i'|=(1-o(1))|S_i|$ for the surviving images and the cut
sizes decrease by a factor $\Theta(q)$, the size bounds hold with labels $b_i-\sigma$
on $\mathcal I-\sigma\subseteq[\sigma,(j-1)\sigma]$. Separation is unchanged.
The cut lower bound gives forward incidence fractions
at most $4L/(q\lambda)$, and reverse counts cannot increase under the injective projection.
Since $|S_i'|\ge |S_i|/2$, replacing $L$ by $4L$ suffices at each of at most $d-2$ steps.
By induction the first output sets lift bijectively to sets $W_i$ of size
$O_d(q^j/|T_i'|)\le |S_i|e^{O(K)}$ covering at least $(0.8-o(1))|S_i|$ points of $S_i$.
We use the two passes in the original space, so no projected target is needed.

There is one recursive call per dimension. The $m$ planar descriptions and the two
passes in each dimension cost $O_d(mqP^2+qK(G+mK))=O_d(qP(G+mP))$ bits in total.
Their combined failure probability is $O_d(me^{-cq})=O_d(\sigma^{-90})$.
Only the two passes in the current dimension test the target, so the bound
$O(\sigma^{-98})$ on a miss with success implies the stated $O_d(\sigma^{-95})$ estimate.
\end{proof}


\begin{thebibliography}{99}
\small\raggedright
\setlength{\itemsep}{2pt}
\setlength{\parskip}{0pt}
\setlength{\parsep}{0pt}
\bibitem{AKS} M. Ajtai, J. Koml\'os and E. Szemer\'edi,
\href{https://doi.org/10.1016/0097-3165(80)90030-8}{A note on Ramsey numbers},
\emph{J. Combin. Theory Ser. A} \textbf{29} (1980), 354--360.
\bibitem{Alon} N. Alon,
\href{https://www.cs.tau.ac.il/~nogaa/PDFS/indaks.pdf}{Independence numbers of triangle-free graphs (remark)},
undated online note, accessed 27~December~2026.
\bibitem{AR} N. Alon and V. R\"odl,
\href{https://doi.org/10.1007/s00493-005-0011-9}{Sharp bounds for some multicolor Ramsey numbers},
\emph{Combinatorica} \textbf{25} (2005), 125--141.
\bibitem{ACM} B. Andrades, M. Campos and R. Morris,
On the multicolour Ramsey numbers $R(3,3,k)$, preprint, \arx{2609.28455v1}~(2026).
\bibitem{Br} D. Brada\v c, Off-diagonal Ramsey numbers, preprint, \arx{2605.28793v3}~(2026).
\bibitem{Ch} K. Chen, Improved bounds for off-diagonal Ramsey numbers, preprint,
\arx{2612.25670v2}~(2026).
\bibitem{CGFS} F. R. K. Chung, R. L. Graham, P. Frankl and J. B. Shearer,
\href{https://doi.org/10.1016/0097-3165(86)90019-1}{Some intersection theorems for ordered sets and graphs},
\emph{J. Combin. Theory Ser. A} \textbf{43} (1986), 23--37.
\bibitem{D} C. Davis and OpenAI Codex (curators),
Off-diagonal Ramsey numbers for fixed clique size, \emph{Solved conjectures}, online research notes,
December~2026, \dn{README}{revision~d0708fd},
\url{https://itsdavis.com/solved-conjectures/results/off-diagonal-ramsey-order/}
(accessed 30~December~2026).
\bibitem{EKS} G. Elekes, H. Kaplan and M. Sharir,
\href{https://doi.org/10.1016/j.jcta.2010.11.008}{On lines, joints, and incidences in three dimensions},
\emph{J. Combin. Theory Ser. A} \textbf{118} (2011), 962--977.
\bibitem{ES} P. Erd\H{o}s and V. T. S\'os,
\href{https://www.renyi.hu/~p_erdos/1980-32.pdf}{Problems and results on Ramsey--Tur\'an type theorems (preliminary report)},
\emph{Congr. Numer.} \textbf{26} (1980), 17--23.
\bibitem{GK} L. Guth and N. H. Katz,
\href{https://doi.org/10.1016/j.aim.2010.05.015}{Algebraic methods in discrete analogs of the Kakeya problem},
\emph{Adv. Math.} \textbf{225} (2010), 2828--2839.
\bibitem{HW} X. He and Y. Wigderson,
\href{https://doi.org/10.37236/9071}{Multicolor Ramsey numbers via pseudorandom graphs},
\emph{Electron. J. Combin.} \textbf{27} (2020), Paper No. P1.32.
\bibitem{KSS} H. Kaplan, M. Sharir and E. Shustin,
\href{https://doi.org/10.1007/s00454-010-9246-3}{On lines and joints},
\emph{Discrete Comput. Geom.} \textbf{44} (2010), 838--843.
\bibitem{Kim} J. H. Kim,
\href{https://doi.org/10.1002/rsa.3240070302}{The Ramsey number $R(3,t)$ has order of magnitude $t^2/\log t$},
\emph{Random Structures Algorithms} \textbf{7} (1995), 173--207.
\bibitem{MV} S. Mattheus and J. Verstra\"ete,
\href{https://doi.org/10.4007/annals.2024.199.2.8}{The asymptotics of $r(4,t)$},
\emph{Ann. of Math.} (2) \textbf{199} (2024), 919--941.
\bibitem{O5} OpenAI,
\href{https://github.com/openai/math/blob/main/preprints/The-Sharp-Logarithmic-Exponent-of-r-5-t-September-24-2026/paper.pdf}{The sharp logarithmic exponent of $r(5,t)$}, preprint, 24~September~2026.
\bibitem{O6} OpenAI,
\href{https://github.com/openai/math/blob/adc7f1241b42e322a6451854ab7e4b4c146bf78a/preprints/Sharp-Logarithmic-Exponents-for-Fixed-Off-Diagonal-Ramsey-Numbers-September-24-2026/paper.pdf}{Sharp logarithmic exponents for fixed off-diagonal Ramsey numbers}, preprint, 24~September~2026.
\bibitem{OSW} A. Orlitsky, A. T. Suresh and Y. Wu,
\href{https://doi.org/10.1073/pnas.1607774113}{Optimal prediction of the number of unseen species},
\emph{Proc. Natl. Acad. Sci. USA} \textbf{113} (2016), 13283--13288.
\bibitem{Qu} R. Quilodr\'an,
\href{https://doi.org/10.1137/090763160}{The joints problem in $\mathbb R^n$},
\emph{SIAM J. Discrete Math.} \textbf{23} (2010), 2211--2213.
\bibitem{Sh} C. Shangguan, A tight lower bound for the Ramsey number $r(4,t)$, preprint, \arx{2612.25127v1}~(2026).
\bibitem{SdZ} S. Stevens and F. de Zeeuw,
\href{https://doi.org/10.1112/blms.12077}{An improved point-line incidence bound over arbitrary fields},
\emph{Bull. Lond. Math. Soc.} \textbf{49} (2017), 842--858.
\end{thebibliography}
\end{document}